\documentclass{amsart}
\usepackage{amsfonts,amscd,amssymb,amsmath,amsthm,mathrsfs,xcolor,lscape,amsmath,amssymb,latexsym, booktabs, rotating, graphicx}
\usepackage{enumerate,enumitem,pifont}
\usepackage[utf8]{inputenc}
\usepackage[colorlinks = true, citecolor = blue,]{hyperref}
\usepackage[english]{babel}

\usepackage[longtable]{multirow}
\usepackage{graphicx}
\usepackage{longtable}
\usepackage{amsmath}
\usepackage{amsthm}
\usepackage{amsfonts}
\usepackage{mathtools}
\usepackage{fullpage}
\usepackage{tikz}
\usepackage{tikz-cd}
\usepackage{amssymb}
\newtheorem{theorem}{Theorem}
\newtheorem{observation}{Observation}

\newtheorem{lemma}{Lemma}
\newtheorem{corollary}{Corollary}

\theoremstyle{definition}

\newtheorem*{remark}{Remark}
\newtheorem{example}{Example}

\usepackage{rotating}
\usepackage{accents}
\usepackage{makecell}
\usepackage[margin=1in]{geometry}

\newcommand{\Q}{\mathbb{Q}}
\newcommand{\Z}{\mathbb{Z}}

\newcommand{\Sp}{\mathrm{Sp}}

\title{Arithmeticity of some double octic monodromy groups}
\author{Tymoteusz Chmiel, Lal Bahadur Sahu, Sandip Singh, Shashank Vikram Singh}

\address{Faculty of Mathematics and Computer Science, Jagiellonian University, Krakow, Poland}
\address{Department of Mathematics, Indian Institute of Technology Bombay, Mumbai, India}
\address{Department of Mathematics, Indian Institute of Technology Bombay, Mumbai, India}
\address{Department of Mathematics, Indian Institute of Science Education and Research, Mohali, India}
\email{tymoteusz.chmiel@uj.edu.pl}
\email{215090034@iitb.ac.in}
\email{sandip@math.iitb.ac.in}
\email{shashank@iisermohali.ac.in}

\begin{document}
\begin{abstract}
We study monodromy groups of one-parameter families of Calabi-Yau threefolds. Our focus is on families whose fibers are birational to double covers of $\mathbb{P}^3$ branched along arrangements of eight planes. Such families are called \emph{double octic} families. We prove, using a criterion by Venkataramana, that monodromy groups of most double octic families are arithmetic.
\end{abstract}
\maketitle
    
\section*{Introduction}

Let $\mathcal{X}\to S$ be a smooth proper morphism of complex varieties such that each fiber $X_t$, $t\in S$, is a Calabi-Yau threefold. The cohomology groups $H^3(X_t,\mathbb{C})$ form a local system on $S$. This system is isomorphic to the system of local solutions of a differential equation $\mathcal{P}y=0$, where $\mathcal{P}$ is the Picard-Fuchs operator of the family, annihilating the period function defined as:
$$y(t)=\int_{\delta_t}\omega_t,\qquad \textnormal{where}\quad \delta_t\in H_3(X_t,\mathbb{C})\quad\textnormal{and}\quad\omega_t\in H^0(X_t,\Omega^3_{X_t}).$$

This local system determines the monodromy representation $\pi_1(S,b)\to\mathrm{GL}\left(H^3(X_b,\mathbb{C})\right)$, $b\in S$, whose image is the monodromy group $\operatorname{Mon}$ of $\mathcal{X}$. In the case of a one-parameter family, the third Betti number of the base fiber is $b_3(X_b)=4$, and a choice of basis realizes $\operatorname{Mon}$ as a subgroup of $\mathrm{GL}(4,\mathbb{C})$. Monodromy action fixes the lattice $H^3(X_b,\mathbb{Z})$ and preserves the (skew-symmetric) cup-product. Thus there exists a symplectic basis such that $\operatorname{Mon}\subset\mathrm{Sp}_4(\mathbb{Z})$. In the cases of interest, $\operatorname{Mon}$ is a Zariski dense subgroup of $\mathrm{Sp}_4(\mathbb{Z})$.

Any finite index subgroup of $\mathrm{Sp}_4(\mathbb{Z})$ is Zariski dense. A Zariski dense subgroup of $\mathrm{Sp}_4(\mathbb{Z})$ whose index is infinite is called \emph{thin} (see \cite{PS14}). Finite index subgroups are called \emph{arithmetic}. It seems hard to decide, given a one-parameter family of Calabi-Yau threefolds, whether its monodromy group is arithmetic or thin.

Among 14 classical hypergeometric groups associated to complete intersections in weighted projective spaces, 7 were proven arithmetic in \cite{S-V14,SS15} (using Venkataramana's arithmeticity criterion from \cite{V87}), and 7 were proven thin in \cite{Brav-Thomas} (using ping-pong). Some arithmetic families were identified in \cite{Hofmann-van Straten, orphan2} by running the Todd-Coxeter algorithm on the generating matrices. A sufficient condition for thinness, depending only on the Picard-Fuchs operator, was found in \cite{simion}.

A double octic Calabi-Yau threefold is a desingularization of a double cover of $\mathbb{P}^3$ branched along a union of eight planes. There are 63 double octic families (see \cite{Cy-Ko}), and the corresponding Picard-Fuchs operators are computed in \cite{Cynk-van Straten, Cynk-vanStraten2}. Of these, 58 have Zariski dense monodromy groups. 14 satisfy the condition from \cite{simion}, and hence have thin monodromy groups (see \cite{shifting}).

In this paper we prove arithmeticity of most double octic monodromy groups. Theorem \ref{th:main} lists the corresponding families. We find explicit words in the local monodromy generators that determine the unipotent elements associated to the highest and second highest roots of the symplectic group $\mathrm{Sp}_4$. This lets us apply Venkataramana's arithmeticity criterion from \cite{V87}.

To simplify computations, we introduce an equivalence relation on the set of differential operators such that monodromy groups in a given equivalence class are either all arithmetic, or all thin. 58 double octic operators fall into 30 equivalence classes, of which at least 7 are thin (see \cite{shifting}) and at least 1 is arithmetic (see \cite{orphan2}). Theorem \ref{th:main} shows that 21 out of the remaining 24 equivalence classes are arithmetic.

Structure of the paper is as follows. Section \ref{sec:monodromy} contains basic facts about one-parameter families, monodromy representations and Picard-Fuchs operators. In Section \ref{sec:double-octics}, we introduce double octic operators, and identify them using an equivalence relation that preserves arithmeticity. In Section \ref{sec:criterion}, after giving the necessary background, we state Venkataramana's arithmeticity criterion as it applies in our case. Sections \ref{sec:MUM} and \ref{sec:orphan} contain computations necessary to prove Theorem \ref{th:main} using this criterion. Appendix provides the list of one-parameter families of double octics and all relevant Picard-Fuchs operators.

\section*{Acknowledgments}

The authors collaboration started under the Seed funding for Collaboration and Partnership Project (SCPP) with grant no. RD/0526-IOE00I0-012 and titled \emph{Monodromy of Picard-Fuchs operators of one-parameter families of Calabi-Yau threefolds and their arithmeticity}. The first and third named authors thank IIT Bombay for supporting this project through the Institute of Eminence funding. The first named author thanks IIT Bombay and the third named author thanks the Faculty of Mathematics and Computer Science of the Jagiellonian University in Kraków for providing warm hospitality. The first named author was also supported by the National Science Center grant no. 2023/49/N/ST1/04089.

This work is going to be a part of the PhD thesis of the second named author, and he thanks IIT Bombay for his PhD scholarship. The last named author acknowledges the support of the NBHM Postdoctoral Fellowship  number 0204/27/(29)/2023/R$\&$D-II/11930, and he thanks IIT Bombay for providing warm hospitality.

\section{Monodromy group of a one-parameter family}\label{sec:monodromy}
	
Let $\Sigma\subset\mathbb{P}^1$ be a finite set, $S:=\mathbb{P}^1\setminus\Sigma$ and let $\pi:\mathcal{X}\rightarrow S$ be a smooth proper morphism with fibers $X_t$, $\dim_\mathbb{C}X_t=n$. Fix a base point $b\in S$, a cycle $\delta\in H_n(X_b,\mathbb{C})$ and a loop $\gamma:[0,1]\rightarrow S$ with $\gamma(0)=\gamma(1)=b$. Using smooth local trivializations, the cycle $\delta$ can be transported along $\gamma$ to obtain another cycle $M_\mathcal{X}^\gamma(\delta)\in H_{n}(X_b,\mathbb{C})$. It is easy to see that $M_\mathcal{X}^\gamma(\delta)$ depends only on the homotopy class of $\gamma$ in $\pi_1(S,b)$. This gives, for each $[\gamma]\in\pi_1(S,b)$, a linear automorphism $M^\gamma_\mathcal{X}\in\mathrm{GL}\big(H_n(X_b,\mathbb{C})\big)$.
	
Fix a holomorphic family of $n$-forms $\omega_t\in H^0(X_t,\Omega^n_{X_t})$, and define \mbox{$\mathrm{Ev}:H_{n}(X_b,\mathbb{C})\ni\delta\mapsto\int_\delta\omega_b\in\mathbb{C}$.} For $[\gamma]\in\pi_1(S,b)$ we put $M^\mathcal{X}_\gamma:=\mathrm{Ev}\circ M^\gamma_\mathcal{X}\in H_{n}(X_b,\mathbb{C})^*\simeq H^{n}(X_b,\mathbb{C})$. This defines an action of the fundamental group $\pi_1(S,b)$ on the middle cohomology group $H^{n}(X_b,\mathbb{C})$ of the fixed fiber $X_b$. The corresponding local system of cohomology groups $H^{n}(X_t,\mathbb{C})$ can also be succinctly described as $R^3\pi^*\mathbb{C}_\mathcal{X}$ (see \cite{Cynk-van Straten}).
	
The representation $\pi_1(S,b)\ni[\gamma]\mapsto M^\mathcal{X}_\gamma\in\mathrm{GL}\big(H^n(X_b,\mathbb{C})\big)$ is called the \emph{monodromy representation}. Its image is the \emph{monodromy group} $\operatorname{Mon}(\mathcal{X})\subset\mathrm{GL}\big(H^n(X_b,\mathbb{C})\big)$. If $[\gamma]\in\pi_1(S,b)$ encircles only one singular point $s\in\Sigma$ once, we call $M_s:=M_\gamma^\mathcal{X}$ a \emph{local monodromy operator at $s$}; $\operatorname{Mon}(\mathcal{X})$ is generated by $M_s$ for $s\in\Sigma$.
	
We focus on families $\mathcal{X}\rightarrow S$ whose fibers $X_t$ are \emph{Calabi-Yau threefolds}, i.e. smooth complex projective varieties of dimension $3$ satisfying $\Omega^{3}_{X_t}\simeq\mathcal{O}_{X_t}$ and $H^1({X_t},\mathcal{O}_{X_t})=0$. We also assume that $b_3(X_t)=4$. By the Bogomolov-Tian-Todorov theorem, this is the case precisely when the universal deformation space of $X_b$ is one-dimensional. We then say that $\mathcal{X}\rightarrow S$ is a \emph{one-parameter family}.

For one-parameter families, the monodromy group admits an alternative description in terms of ordinary differential equations. Fix a holomorphic family $\omega_t\in H^0(X_t,\Omega^{3}_{X_t})$ of non-vanishing holomorphic $3$-forms and a smooth family of $3$-cycles $\delta_t\in H_3(X_t,\mathbb{C})$, both defined in some neighbourhood $U\subset S$ of the \mbox{base point $b$}. The \emph{period function} associated with these choices is $$y(t):=\int_{\delta_t}\omega_t$$

Since $\dim H^3(X_{t},\mathbb{C})=b_3(X_t)=4$, the sections $\nabla_{\tfrac{\partial}{\partial t}}^i\omega_{t}$, $i=0,\cdots4$, are linearly dependent over $\mathcal{O}(U)$. Thus the period function satisfies a differential equation $\mathcal{P}y=0$ for some order-four linear differential operator $\mathcal{P}\in\mathcal{O}(U)\langle\tfrac{\partial}{\partial t}\rangle$ of order $4$. $\mathcal{P}$ is called a \emph{Picard-Fuchs operator} of the family $\mathcal{X}\rightarrow S$. In the case where $S$ is a Zariski open subset of $\mathbb{P}^1$, we may assume that $U=S$ and $\mathcal{P}\in\mathbb{C}(t)\langle\tfrac{\partial}{\partial t}\rangle$  (see \cite{Hofmann}).
	
Let $\Theta:=t\cdot\frac{d}{dt}$ be the logarithmic derivative. We write differential operators in the \emph{$\Theta$-form}:
	\begin{equation}\label{eq:d-form}
		\mathcal{P}=\mathcal{P}(\Theta,t)=\Theta^4+q_{3}(t)\Theta^3+q_2(t)\Theta^2+q_1(t)\Theta+q_0(t),\quad\quad q_i(t)\in\mathbb{C}(t)\textnormal{ for } i=0,\cdots,3	
	\end{equation}
	\noindent 
	
Let $\operatorname{Sol}_t(\mathcal{P})$ denote the space of holomorphic solutions of the differential equation $\mathcal{P}=0$ in a neighbourhood of $t\in S$ and fix a base point $b\in S$. Any solution $y\in\operatorname{Sol}_b(\mathcal{P})$ can be continued analytically along a loop $\gamma:[0,1]\rightarrow S$ and the resulting function $M^\mathcal{P}_{\gamma}(y)$ is again a solution of $\mathcal{P}=0$ near $b$. This defines another monodromy representation $\pi_1(S,b)\ni[\gamma]\mapsto M^\mathcal{P}_\gamma\in \mathrm{GL}\big(\operatorname{Sol}_b(\mathcal{P})\big)$, whose image is the monodromy group \mbox{$\operatorname{Mon}(\mathcal{P})\subset\mathrm{GL}\big(\operatorname{Sol}_b(\mathcal{P})\big)$.}
	
Local systems $\operatorname{Sol}_t(\mathcal{P})$ and $H^3(X_t,\mathbb{C})$ are isomorphic, hence the monodromy groups $\operatorname{Mon}(\mathcal{X})$ and $\operatorname{Mon}(\mathcal{P})$ are isomorphic as well. More precisely, for a fixed base point $b\in S$ we have $H^3(X_b,\mathbb{C})\simeq\operatorname{Sol}_b(\mathcal{P})\simeq\mathbb{C}^4$ and using this identifications $\operatorname{Mon}(\mathcal{X})$ and $\operatorname{Mon}(\mathcal{P})$ are conjugate subgroups of $\mathrm{GL}(4,\mathbb{C})$. We denote this group (defined up to conjugation) as $\operatorname{Mon}\subset\mathrm{GL}(4,\mathbb{C})$.
	
Two realizations of the linear group $\operatorname{Mon}$ complement each other. Let $M_0\in\operatorname{Mon}$ be a local monodromy operator at $0$, acting on the cohomology group $H^3(X_b,\mathbb{C})$. By the Local Monodromy Theorem there exist matrices $U,D\in\mathrm{GL}(4,\mathbb{C})$ such that $(U-\operatorname{Id})^4=0$, $D$ is diagonal with roots of unity on the diagonal, and $M_0=DU=UD$. Jordan forms of $D$ and $U$ can be determined from the action on the solution space $\operatorname{Sol}_b(\mathcal{P})$. Let $\mathcal{P}=\mathcal{P}(\Theta,t)$ as in (\ref{eq:d-form}). The \emph{local exponents} of $\mathcal{P}$ at $0$ are roots of the \emph{indicial equation} $\mathcal{P}(X,0)=0$, where $X$ is a variable. For an arbitrary operator local exponents can be any complex numbers but when $\mathcal{P}$ is a Picard-Fuchs operator of a one-parameter family we have just the following possibilities:
	
\begin{small}
\begin{center}
\begin{tabular}{|c|c|c|c|}
	\hline
	Name of the singularity & Local exponents& Jordan form of $U$ & Jordan form of $D$\\
	\hline
	\makecell{Point of \\ maximal unipotent monodromy, \\ or MUM point}& \makecell{$(\alpha,\alpha,\alpha,\alpha),$\\
    $\alpha\in\mathbb{Q}$} &
			$\begin{pmatrix}
				1&1&0&0\\0&1&1&0\\0&0&1&1\\0&0&0&1\\
			\end{pmatrix}$&
			$\begin{pmatrix}
				e^{2\pi i \alpha}&0&0&0\\0&e^{2\pi i \alpha}&0&0\\0&0&e^{2\pi i \alpha}&0\\0&0&0&e^{2\pi i \alpha}\\
			\end{pmatrix}$\\
			\hline
			
			Point of type K& \makecell{$(\alpha,\alpha,\beta,\beta),$\\ $\alpha,\beta\in\mathbb{Q}$} &
			$\begin{pmatrix}
				1&1&0&0\\0&1&0&0\\0&0&1&1\\0&0&0&1\\
			\end{pmatrix}$&
			$\begin{pmatrix}
				e^{2\pi i \alpha}&0&0&0\\0&e^{2\pi i \alpha}&0&0\\0&0&e^{2\pi i \beta}&0\\0&0&0&e^{2\pi i \beta}\\
			\end{pmatrix}$\\
			\hline
			
			\makecell{Conifold point, \\ or point of type C}& \makecell{$(\alpha,\beta,\beta,\gamma),$\\ $\alpha,\beta,\gamma\in\mathbb{Q}$} &
		$\begin{pmatrix}
			1&0&0&0\\0&1&1&0\\0&0&1&0\\0&0&0&1\\
		\end{pmatrix}$&
		$\begin{pmatrix}
			e^{2\pi i \alpha}&0&0&0\\0&e^{2\pi i \beta}&0&0\\0&0&e^{2\pi i \beta}&0\\0&0&0&e^{2\pi i \gamma}\\
		\end{pmatrix}$\\
		\hline
		
		\makecell{Finite order singularity, \\ or point of type F}& \makecell{$(\alpha,\beta,\gamma,\delta),$\\ $\alpha,\beta,\gamma,\delta\in\mathbb{Q}$} &
		$\begin{pmatrix}
			1&0&0&0\\0&1&0&0\\0&0&1&0\\0&0&0&1\\
		\end{pmatrix}$&
		$\begin{pmatrix}
			e^{2\pi i \alpha}&0&0&0\\0&e^{2\pi i \beta}&0&0\\0&0&e^{2\pi i \gamma}&0\\0&0&0&e^{2\pi i \delta}\\
		\end{pmatrix}$\\
		\hline
	\end{tabular}
\end{center}
\end{small}
Here $\alpha,\beta,\gamma,\delta$ are all distinct. Note that if local exponents at a singular point $0$ are four distinct integers, the local monodromy $M_0$ is trivial. Such points, technically of type F, are also called \emph{apparent singularities}. Local exponents at non-singular points are $0,1,2,3$.
	
To study arithmetic properties of the monodromy group $\operatorname{Mon}$, we use the following observations.
	
\begin{observation}\label{ob:1}
	Let $\mathcal{X}\rightarrow S$ be a one-parameter family and $b\in S$ a base point. Then there exists a basis of $H^3(X_b,\mathbb{C})$ in which the monodromy representation is symplectic, i.e. $\operatorname{Mon}(\mathcal{X})\subset\Sp_4(\mathbb{Z})$.
\end{observation}
	
\begin{proof}
	The vector space $H^3(X_{b},\mathbb{C})$ contains a monodromy-invariant lattice $H^3(X_{b},\mathbb{Z})$ and the cup product $\cup:H^3(X_{b},\mathbb{Z})\times H^3(X_{b},\mathbb{Z})\rightarrow H^6(X_{b},\mathbb{Z})\simeq\mathbb{Z}$ defines a monodromy-invariant symplectic form. Thus there exists a symplectic basis with respect to which \mbox{$\operatorname{Mon}(\mathcal{X})\subset \Sp_4(\mathbb{Z})$}.
\end{proof}	
	
\begin{observation}\label{ob:2}
	Let $\mathcal{P}$ be a differential operator of order $4$ and assume that $y_1,\cdots,y_4\in\operatorname{Sol}_b(\mathcal{P})$ span a monodromy-invariant lattice. Fix $[\gamma]\in\pi_1(S,b)$ and let $M_\gamma$ be the matrix of $M_\gamma^\mathcal{P}\in\operatorname{Mon}(\mathcal{P})$ with respect to the basis $y_1,\cdots,y_4$. Then the coefficients of $M_\gamma$ can be efficiently computed using an explicit algorithm.
\end{observation}
	
\begin{proof}
	Choose a polygonal chain with vertices $b=a_0,\ a_1,\ \cdots,\ a_{n-1},\ a_n=b$, $a_i\in S$, homotopic to $\gamma$. For every non-singular point $a\in S$ there exist a fundamental system of solutions, i.e. a linearly independent set of holomorphic functions $g_1,\cdots,g_4\in \operatorname{Sol}_a(\mathcal{P})$ defined on some open set $a\in U_a\subset S$. Furthermore, power series expansions of $g_i$, $i=1,\cdots,4$, can be effectively computed using the Frobenius method (see \cite{Ince}).
		
	Adding vertices if necessary, we assume that $U_{a_i}\cap U_{a_{i+1}}\neq\varnothing$ for all $i=0,\cdots,n-1$ and let $c_i\in U_{a_i}\cap U_{a_{i+1}}$. Given any solution $f\in \operatorname{Sol}_{a_i}(\mathcal{P})$ we can compute its analytical continuation $g$ to $U_{a_{i+1}}$ by considering a fundamental system of solutions $g_1,\cdots,g_4\in\operatorname{Sol}_{a_{i+1}}(\mathcal{P})$ and solving system of equations:
	$$\begin{bmatrix}
		f(c_i)\\f'(c_i)\\f''(c_i)\\f'''(c_i)
	\end{bmatrix}=\begin{bmatrix}
		X_1g_1(c_i)+X_2g_2(c_i)+X_3g_3(c_i)+X_4g_4(c_i)\\
		X_1g_1'(c_i)+X_2g_2'(c_i)+X_3g_3'(c_i)+X_4g_4'(c_i)\\
		X_1g_1''(c_i)+X_2g_2''(c_i)+X_3g_3''(c_i)+X_4g_4''(c_i)\\
		X_1g_1'''(c_i)+X_2g_2'''(c_i)+X_3g_3'''(c_i)+X_4g_4'''(c_i)\\
	\end{bmatrix}.$$
	Then $g:=X_1g_1+X_2g_2+X_3g_3+X_4g_4$ is the desired analytic continuation (see \cite{vEvS}).
		
	By repeated applications of this process we can compute the coefficients $\alpha_j(y)$ of $M_\gamma^\mathcal{P}(y)=\sum_{j=1}^4\alpha_j(y)y_j$ for any $y\in \operatorname{Sol}_b(\mathcal{P})$. In general, since we must use finite truncations of the power series expansions to evaluate solutions at $c_i$, we only obtain approximations of $\alpha_j(y)\in\mathbb{C}$. But since $y_1,\cdots,y_4$ generate a monodromy-invariant lattice, we have $m_{ij}:=\alpha_j(y_i)\in\mathbb{Z}$ for all $i,j=1,\cdots,4$. Hence sufficient accuracy allows us to deduce the exact values of $m_{ij}$, which are the coefficients of $M_\gamma$.
\end{proof}
	
\begin{remark}
	Observation \ref{ob:2} requires the identification of an appropriate spanning set. As discussed in \cite{orphan2}, it is easy to find solutions spanning the monodromy-invariant $\mathbb{Q}$-vector space $H^3(X_b,\mathbb{Q})\subset\operatorname{Sol}_{b}(\mathcal{P})$. In general, they span only a lattice commensurable with $H^3(X_b,\mathbb{Z})$. In this case analytic continuation yields matrices with rational coefficients and an additional argument is needed to conclude that the approximations are valid. As is usual in the literature (see \cite{vEvS,Hofmann,Hofmann-van Straten}), we do not dwell on this caveat and we assume that the matrices are identified correctly.
\end{remark}
	
\section{Double octic operators}\label{sec:double-octics}
	
In this paper we study monodromy groups of \emph{double octic Calabi-Yau threefolds}. Let $X\xrightarrow{2:1}\mathbb{P}^3$ be a double cover branched along an arrangement of eight planes $P_1\cup\cdots\cup P_8=O\subset\mathbb{P}^3$. This double cover is singular. Assume that the planes $P_1,\cdots,P_8$ are distinct, no four intersect in a line, and all six-tuple intersections are empty. Then the singularities of $X$ can be resolved in such a way that the obtained resolution $\widetilde{X}$ is a Calabi-Yau threefold (see \cite{double-covers}). We call $\widetilde{X}$ a \emph{double octic} associated with the \emph{octic arrangement} $O$.
	
Assume that the branching locus $O\subset\mathbb{P}^3$ is defined by an equation $P(x,y,z,u)=0$, where $P$ is a product of eight linear factors. The double cover $X$ can be considered as a subvariety of the weighted projective space $\mathbb{P}(4,1,1,1,1)$ defined by the equation $w^2=P(x,y,z,u)$. The holomorphic $3$-form is given by $$\omega=\frac{dx\wedge dy\wedge dz}{w}=\frac{dx\wedge dy\wedge dz}{\sqrt{P(x,y,z,1)}}$$
	
Deformation of a double octic is a double octic, hence any one-parameter family of double octics $\widetilde{X}_t$ comes from a family of octic arrangements $O_t$ (see \cite{Cy-Ko}). If $P_t(x,y,z,u)=0$ is the equation defining $O_t$, the corresponding double cover $X_t$ is defined by $w^2=P_t(x,y,z,u)$ and the canonical form is $\omega_t$. For a fixed family $\delta_t\in H_3(\widetilde{X}_t,\mathbb{C})$, the period function is
	\begin{equation*}\label{period-function}
		y(t):=\displaystyle\int_{\delta_t}\frac{dx\wedge dy\wedge dz}{\sqrt{P_t(x,y,z,1)}}
	\end{equation*}
\noindent We use the labeling of octic arrangements from \cite{Cy-Ko} and refer to the Picard-Fuchs operator annihilating its period function using the same number. We call these operators \emph{double octic operators}.
	
Period function, and hence the associated Picard-Fuchs operator, is not unique. We can change the coordinate $t\in\mathbb{P}^1$ by a M\"obius transformation. We can also rescale the family of holomorphic $3$-forms via $\omega_t\mapsto f(t)\omega_t$, where $f$ is any algebraic function on the parameter space. This changes the period function from $y(t)$ to $f(t)y(t)$. Finally, if $F:\mathbb{P}^1\rightarrow\mathbb{P}^1$ is a non-constant map, we can form the pull-back family $F^*\mathcal{X}$ whose period function is $(y\circ F)(t)$ and which fits into the commutative diagram
	$$
	\begin{tikzcd}
		F^*\mathcal{X} \arrow[r]\arrow[d]  & \mathcal{X} \arrow[d] \\
		\mathbb{P}^1 \arrow[r, "F"]  & \mathbb{P}^1 
	\end{tikzcd}
	$$
\noindent To accommodate this ambiguities, we introduce three modifications of an operator $\mathcal{P}=\mathcal{P}(\Theta_t,t)$.
	
\begin{enumerate}
\item
		
\textbf{M\"obius transformations}
		
Let $m:\mathbb{P}^1\rightarrow\mathbb{P}^1$ be the \emph{M\"obius transformation} given by $m(t)=\frac{at+b}{ct+d}$. This change of coordinates yields a new operator $\mathcal{Q}:=\mathcal{P}\big(\Theta_{m(t)},m(t)\big)$. M\"obius reparameterizations are useful for normalizations of the operator. For example, we can always assume that the singularity of interest is located at $t=0$. They are also useful in deciding whether an operator is a non-trivial pull-back.
		
\item
		
\textbf{Shifts of local exponents}
		
Let $\alpha\in\mathbb{C}$. \emph{Shift of local exponents of $\mathcal{P}$ at $0$ by $\alpha$} is the operator defined as $\mathcal{P}(\alpha):=\mathcal{P}(\Theta_t-\alpha,t)$. Note that $\big(\mathcal{P}(\alpha)\big)(\beta)=\mathcal{P}(\alpha+\beta)$, so that every operator defines an equivalence class of all its shifts. If $(a_1,\cdots,a_4)$, resp. $(b_1,\cdots,b_4)$, are local exponents of $\mathcal{P}$ at $0$, \mbox{resp. at $\infty$,} then local exponents of $\mathcal{P}(\alpha)$ at $0$, \mbox{resp. at $\infty$,} are $(a_1+\alpha,\cdots,a_4+\alpha)$, resp. $(b_1-\alpha,\cdots,b_4-\alpha)$. Local exponents at other points are not affected. If $f(t)$ is a solution of $\mathcal{P}f=0$, then $g(t):=t^\alpha f(t)$ is a solution of $\mathcal{P}(\alpha)g=0$.
		
\item \textbf{Pull-backs}

Let $F:\mathbb{P}^1_t\rightarrow\mathbb{P}_u^1$ be a non-constant map of degree at least $2$. For a function $f=f(u)$ we define its pull-back as $f^*(t):=f\left(F(t)\right)$. For every differential operator $\mathcal{Q}$ on $\mathbb{P}_u^1$ there exists a unique differential operator $\mathcal{Q}^*$ on $\mathbb{P}^1_t$ such that $(\mathcal{Q}f)^*=\mathcal{Q}^*f^*$ for all holomorphic functions $f$. We say that $\mathcal{P}:=\mathcal{Q}^*$ is the \emph{pull-back of $\mathcal{Q}$ under $F$}.
		
To illustrate, we consider the case of quadratic pull-back. Let $\mathcal{P}=\mathcal{P}(\Theta_t,t)$ and \mbox{$\mathcal{Q}=\mathcal{Q}(\Theta_u,u)$}. If $\mathcal{P}$ is the pull-back of $\mathcal{Q}$ under the map $\mathbb{P}^1_t\ni t\mapsto t^2\in\mathbb{P}^1_u$, we have $\mathcal{P}(\Theta_t,t)=\mathcal{Q}(\Theta_u^*,u^*)$ and $u^*=t^2$. As $u=\Theta_u u$, the universal property of pull-back gives:
$$
t^2=u^*=(\Theta _u u)^*=\Theta^*_u u^*=\Theta^*_u t^2\quad\Longrightarrow\quad \Theta^*_u=\frac{\Theta_t}{2}
$$
Hence $\mathcal{P}(\Theta_t,t)=\mathcal{Q}(\frac{\Theta_t}{2},t^2)$ and we can recover $\mathcal{Q}$ as $\mathcal{Q}(\Theta_u,u)=\mathcal{P}(2\Theta_u,\sqrt{u})$. If $f(t)$ is a solution of $\mathcal{P}f=0$, then there is a solution $g(u)$ of $\mathcal{Q}g=0$ such that $f(t)=g(t^2)$.
		
\end{enumerate}
	
Let $\mathcal{P}$ and $\mathcal{Q}$ be differential operators. We say that $\mathcal{Q}$ is a \emph{simplification of $\mathcal{P}$} if $\mathcal{P}$ can be obtained from $\mathcal{Q}$ using a sequence of M\"obius transformations, shifts of local exponents and pull-backs under $t\mapsto t^n$. Note that we restrict our attention to pull-backs ramified at two points only. Pull-backs of this type, together with M\"obius transformations and shifts of local exponents, suffice to simplify all double octic operators.
	
If $\mathcal{Q}$ is a simplification of $\mathcal{P}$, changes in the monodromy group can be studied one modification at a time. Operators related by M\"obius transformations have conjugate monodromy groups. For shifts of double octic operators, \cite[Theorem 1]{shifting} implies that $\operatorname{Mon}(\mathcal{P})$ is arithmetic if and only if $\operatorname{Mon}\big(\mathcal{P}(\alpha)\big)$ is arithmetic. This leaves pull-backs.
	
\begin{lemma}
If $\mathcal{P}$ is a pull-back of $\mathcal{Q}$ under $t\mapsto t^n$, then $\operatorname{Mon}(\mathcal{P})\subset\operatorname{Mon}(\mathcal{Q})$ and $[\operatorname{Mon}(\mathcal{Q}):\operatorname{Mon}(\mathcal{P})]\leq n$.
\end{lemma}
	
\begin{proof}
For simplicity, we restrict our attention to the case when the only finite singularities of $\mathcal{Q}$ are \mbox{$0$ and $1$}, and $n=2$. Consequently, the only finite singularities of $\mathcal{P}$ \mbox{are $0,\ 1$ and $-1$.} The argument generalizes to arbitrary cases in a straightforward way.
		
Denote the map $t\mapsto t^2$ by $\mathrm{sq}:\mathbb{P}^1_t \rightarrow\mathbb{P}^1_u$. Let $S:=\mathbb{A}^1\setminus\{0,1,-1\}$. For a path $\eta:[0,1]\rightarrow S$ we put $\eta^r(v):=\eta(1-v)$. Fix a base-point $b\in(0,1)$ and paths $\delta:[0,1]\rightarrow (0,1)$ with $\delta(0)=b,\delta(1)=b^2$ and $\varepsilon:[0,1]\rightarrow S$ with $\varepsilon(0)=b,\varepsilon(1)=-b$. Let $\gamma_0\in\pi_1(S,b^2)$ be a loop around $0$ such that $\mathrm{sq}\circ\varepsilon=\gamma_0$. Note that $\mathrm{sq}\circ\varepsilon^r=\gamma_0^{-1}$. Let $\gamma_1\in\pi_1(S,b^2)$ be any loop around $1$, and let $\gamma_{2}\in\pi_1(S,-b)$ be a loop around $-1$ such that $\mathrm{sq}\circ\gamma_{2}=\gamma_1$. Put $\delta_0:=\delta^{r}\gamma_0\delta$, $\delta_1:=\delta^{r}\gamma_1\delta$ and $\delta_{2}:=\varepsilon^{r}\gamma_{2}\varepsilon$. Local monodromy operators $M^\mathcal{Q}_{\gamma_0}$ and $M^\mathcal{Q}_{\gamma_1}$ generate $\operatorname{Mon}(\mathcal{Q})$, while $M^\mathcal{P}_{\delta_0},M^\mathcal{P}_{\delta_1}$ and $M^\mathcal{P}_{\delta_{2}}$ generate $\operatorname{Mon}(\mathcal{P})$.
        
Let $f_1(t)\cdots,f_4(t)$ be some basis of $\operatorname{Sol}_{b^2}(\mathcal{Q})$. The functions $f_1(t^2)\cdots,f_4(t^2)$ form a basis of $\operatorname{Sol}_{b}(\mathcal{P})$. With respect to these bases we have  $M^\mathcal{P}_\eta=M^\mathcal{Q}_{\mathrm{sq}\circ\eta}$ for any $\eta\in\pi_1(S,b)$. Consequently, $M^\mathcal{P}_{\delta_0}=\left( M^\mathcal{Q}_{\gamma_0}\right)^2$, $M^\mathcal{P}_{\delta_1}=M^\mathcal{Q}_{\gamma_1}$ and $M^\mathcal{P}_{\delta_{2}}=\left(M^\mathcal{Q}_{\gamma_0}\right)^{-1}M^\mathcal{Q}_{\gamma_1}M^\mathcal{Q}_{\gamma_0}$. Thus $\operatorname{Mon}(\mathcal{P})\subset\operatorname{Mon}(\mathcal{Q})$.
		
		Put $G:=\operatorname{Mon}(\mathcal{Q})$, $H:=\operatorname{Mon}(\mathcal{P})$ and let $M_0,M_1\in G$ be the local monodromy operators around $0,1$ respectively. As explained above, we have $H=\langle M_0^2,M_1,M_0M_1M_0^{-1}\rangle\subset G$. Since $M_1\in H$, we have $M_1HM_1^{-1}=H$. Furthermore, $M_0(M_0^2)M_0^{-1}=M_0^2\in H$, $M_0(M_1)M_0^{-1}\in H$ and $M_0(M_0M_1M_0^{-1})M_0^{-1}=M_0^2M_1M_0^{-2}\in H$. As $M_0,M_1$ generate $G$, we see that $H$ is normal in $G$. For an element $X\in G$ let $[X]\in G/H$ denote its coset. Then $G/H=\big\langle[M_0],[M_1]\big\rangle=\big\langle[M_0]\big\rangle$ because $[M_1]=[\operatorname{Id}]$. But $[M_0^2]=[\operatorname{Id}]$ as well, hence $\#\left(G/H\right)\leq 2$.
	\end{proof}
	\noindent Note that even though the operator $\mathcal{Q}$ is in some sense simpler than $\mathcal{P}$, e.g. it has less singularities and lower degree, the monodromy group $\operatorname{Mon}(\mathcal{Q})$ is \emph{larger} than $\operatorname{Mon}(\mathcal{P})$. However, it has less generators.
	
	All of the above gives the following corollary:
\begin{corollary}\label{cor}
Let $\mathcal{Q}$ be a simplification of a double octic operator $\mathcal{P}$. Assume that the monodromy group $\operatorname{Mon}(\mathcal{Q})$ is a Zariski dense subgroup of $\mathrm{Sp}_4(\mathbb{Z})$. Then $\operatorname{Mon}(\mathcal{Q})$ is arithmetic if and only if \mbox{$\operatorname{Mon}(\mathcal{P})$ is arithmetic.}
\end{corollary}
	
	The assumption that the monodromy group of the simplification is a subgroup of $\mathrm{Sp}_4(\mathbb{Z})$ is necessary. It is possible to `oversimplify' a Picard-Fuchs operator in such a way that simplification no longer admits an invariant symplectic form. To illustrate both the process of simplification and the possibility of oversimplification, we present in detail the following example.
	
\begin{example}\label{ex:99}
		
We start with the octic Arrangement 99 (see Appendix):
\begin{center}
	\(\displaystyle  \left( x+y+z \right)  \left( -x-z+w \right)  \left( (y+z)t-x \right)  \left( (y-z+w)t+x+y \right) xyzw\)
\end{center}
The corresponding Picard-Fuchs operator is
		
\(\mathcal{P}(\Theta,t)=16\,{\Theta}^{4}+ \left( 176\,{\Theta}^{4}+160\,{\Theta}^{3}+160\,{\Theta}^{2}+80\,\Theta+16 \right) t+ \left( 880\,{\Theta}^{4}+1408\,{\Theta}^{3}+1728\,{\Theta}^{2}+1120\,\Theta+295 \right) {t}^{2}+ \left( 2640\,{\Theta}^{4}+5664\,{\Theta}^{3}+7744\,{\Theta}^{2}+5616\,\Theta+1651 \right) {t}^{3}+ \left( 5248\,{\Theta}^{4}+13760\,{\Theta}^{3}+20272\,{\Theta}^{2}+15264\,\Theta+4628 \right) {t}^{4}+ \left( 7168\,{\Theta}^{4}+22144\,{\Theta}^{3}+35024\,{\Theta}^{2}+27056\,\Theta+8256 \right) {t}^{5}+ \left( 6720\,{\Theta}^{4}+24192\,{\Theta}^{3}+41024\,{\Theta}^{2}+33120\,\Theta+10356 \right) {t}^{6}+ \left( 4160\,{\Theta}^{4}+17536\,{\Theta}^{3}+31872\,{\Theta}^{2}+27136\,\Theta+8828 \right) {t}^{7}+192\, \left( \Theta+1 \right)  \left( 8\,{\Theta}^{3}+32\,{\Theta}^{2}+47\,\Theta+24 \right) {t}^{8}+\)
		
		\(64\, \left( \Theta+2 \right)  \left( \Theta+1 \right)  \left( 2\,\Theta+3 \right) ^{2}{t}^{9}\)
		
\noindent It has the following singularities and local exponents, listed in its Riemann symbol:
    \[\left\{\begin{tabular}{*{6}c}
		-1& -1/2& 0& $\alpha$ & $\beta$ & $\infty$\\ 
		\hline
		0& 0& 0& 0& 0& 1\\
		0& 1/2& 0& 1& 1& 3/2\\
		0& 1/2& 0& 3& 3& 3/2\\
		0& 1& 0& 4& 4& 2\\
	\end{tabular}\right\}\]
Here $\alpha,\beta\in\mathbb{C}$ are roots of the polynomial $2{t}^{2}+2t+1$. We start with a linear change of coordinates $\mathcal{P}_1:=\mathcal{P}(\Theta,t-\frac12)$. Operator $\mathcal{P}_1$ depends only on $t^2$ and has symmetric Riemann symbol:
	\[\left\{\begin{tabular}{*{6}c}
		-1/2& 0& 1/2& $i/2$ & $-i/2$ & $\infty$\\ 
		\hline
		0& 0& 0& 0& 0& 1\\
		0& 1/2& 0& 1& 1& 3/2\\
		0& 1/2& 0& 3& 3& 3/2\\
		0& 1& 0& 4& 4& 2\\
	\end{tabular}\right\}\]
We deduce that $\mathcal{P}_1$ is a pull-back of $\mathcal{Q}:=\mathcal{P}_1(2\Theta,\sqrt{t})$. Simplified operator $\mathcal{Q}$ has only four singular points:
	\[\left\{\begin{tabular}{*{4}c}
		1/4& 0&  $-1/4$ &  $\infty$\\ 
		\hline
		0& 0& 0& 1/2\\
		0& 1/4& 1& 3/4\\
		0& 1/4& 3& 3/4\\
		0& 1/2& 4& 1\\
	\end{tabular}\right\}\]
Singularity at $0$ is of type C and eigenvalues of the local monodromy operator $M_0$ are $e^{2\pi i\cdot 0}=1$, $e^{2\pi i\cdot \frac{1}{4}}=i$ and $e^{2\pi i\cdot \frac{1}{2}}=-1$. Generalized eigenspace for the eigenvalue $i$ is two-dimensional, hence $\operatorname{tr}M_0=2i$. Thus there is no basis of solutions such that $\operatorname{Mon}(\mathcal{Q})\subset\mathrm{Sp}_4(\mathbb{Z})$. It follows that even though the original operator is a pull-back of a simpler one, the corresponding family is not a pull-back of a simpler family.
		
\end{example}
	
Let $\mathrm{R}$ be the smallest symmetric, transitive relation on the set of double octic operators such that $\mathrm{R}(\mathcal{P},\mathcal{Q})$ holds whenever $\mathcal{Q}$ is a simplification of $\mathcal{P}$. Corollary \ref{cor} implies that if an operator $\mathcal{P}$ has arithmetic monodromy group, then every operator in its equivalence class $[\mathcal{P}]_\mathrm{R}$ has arithmetic monodromy group.
	
Distinct double octic operators can lie in the same $\mathrm{R}$-equivalence class (see \cite{Cynk-van Straten}). Each class contains an operator which is not a pull-back and then the monodromy group is maximal. Sometimes we prefer to work with a non-simplified operator: its monodromy group is smaller, but additional generators can be helpful in establishing arithmeticity criterion \cite{V87}.

The list of operators used in the following sections, together with the corresponding arrangements of eight planes, can be found in the Appendix. There are 63 arrangements of eight planes in $\mathbb{P}^3$ that define one-parameter families of Calabi-Yau threefolds. Of these 63 families, 7 have Picard-Fuchs operators of \mbox{order 2} (they correspond to Arrangements 4, 13, 34, 72, 261, 264 and 270, see \cite{Cynk-van Straten}). Double octic operators of \mbox{order 4} with thin monodromy group were identified in \cite{shifting}, using results from \cite{simion}. They correspond to the following 14 Arrangements:
$$
2,\ 10,\ 16,\ 21,\ 53,\ 96,\ 100,\ 155,\ 200,\ 242,\ 246,\ 267,\ 275,\ 276
$$

In Sections \ref{sec:MUM} and \ref{sec:orphan}, using Venkataramana's arithmeticity criterion \cite{V87}, we prove our main theorem.
	\begin{theorem}\label{th:main}
		Let $\mathcal{P}$ be a Picard-Fuchs operator of a family of double octic Calabi-Yau threefolds corresponding to one of the following Arrangements:
		\begin{align*}
			&5,\ 20,\ 33,\ 70,\ 94,\ 95,\ 97,\ 98,\ 99,\ 144,\ 152,\ 153,\ 154,\ 197,\ 198,\ 199,\\
			&244,\ 248,\ 250,\ 251,\ 253,\ 254,\ 255,\ 256,\ 257,\ 258,\ 259,\ 262,\ 266,\ 268,\ 273,\ 274
		\end{align*}
		Then the monodromy group $\operatorname{Mon}(\mathcal{P})$ is arithmetic.
	\end{theorem}

\begin{remark}
Combining Theorem \ref{th:main} with results from \cite{shifting}, arithmeticity/thinness of the monodromy group is established for all but 10 double octic operators. With respect to the relation $\mathrm{R}$, they fall into just 3 equivalence classes:
\begin{equation*}[8]_\mathrm{R}=\{8,\ 36,\ 73,\ 249,\ 265\},\quad
[35]_\mathrm{R}=\{35,\ 71,\ 247,\ 252\},\quad [243]_\mathrm{R}=\{243\}\end{equation*}
    \end{remark}
	
\section{Venkataramana's arithmeticity criterion \cite{V87} for subgroups of  $\mathrm{Sp}_4(\mathbb{Z})$}\label{sec:criterion}

Consider the vector space $\mathbb{Q}^4$ and a non-degenerate symplectic form $\Omega$ on $\mathbb{Q}^4$. Let $\epsilon_1,\epsilon_2,\epsilon_2^*,\epsilon_1^*$ be a basis of $\mathbb{Q}^4$ such that the matrix of $\Omega$, with respect to this basis, is the anti-diagonal matrix
\[J=\begin{pmatrix}
0 & 0 & 0 & \lambda_1 \\
0 & 0 & \lambda_2 & 0 \\
0 & -\lambda_2 & 0 & 0 \\
-\lambda_1 & 0 & 0 & 0
\end{pmatrix}\]
where $\lambda_1,\lambda_2\in\mathbb{Q}^*$. Let $\Sp_4$ denote the symplectic group $\Sp_J(\mathbb{Q})$ of the form $J$.

The subgroup $$\mathrm{T}=
\left\{
\begin{pmatrix}
t_1 & 0 & 0 & 0 \\
0 & t_2 & 0 & 0 \\
0 & 0 & t_2^{-1} & 0 \\
0 & 0 & 0 & t_1^{-1}
\end{pmatrix}
:t_1,t_2\in \mathbb{Q}^*
\right\}$$ 
of the diagonal matrices in $\Sp_4$ forms a maximal torus. This maximal torus determines a root-system on $\Sp_4$ as the following. For \(i=1,2\), define the character $\chi_i:\mathrm{T}\to \mathbb{Q}^*$ by
\[
\chi_i\left(
\begin{pmatrix}
t_1 & 0 & 0 & 0 \\
0 & t_2 & 0 & 0 \\
0 & 0 & t_2^{-1} & 0 \\
0 & 0 & 0 & t_1^{-1}
\end{pmatrix}
\right)=t_i.
\]
Using the maximal torus $\mathrm{T}$ of $\Sp_4$, we get the root system $\Phi=\{\chi_1^2,\chi_2^2,\chi_1^{-2},\chi_2^{-2},
\chi_1\chi_2,\chi_1\chi_2^{-1},
\chi_1^{-1}\chi_2,\chi_1^{-1}\chi_2^{-1}\}$ of the symplectic group $\mathrm{Sp}_4$. If we fix the set 
$\Delta=\{\chi_1\chi_2^{-1},\chi_2^2\}$ of simple roots in $\Phi$, then the set $\Phi^+=\{\chi_1\chi_2^{-1},\chi_2^2, \chi_1^2,\chi_1\chi_2\}$ forms the set of positive roots, and the set $\Phi^-=\{\chi_1^{-1}\chi_2,\chi_2^{-2}, \chi_1^{-2},\chi_1^{-1}\chi_2^{-1}\}$ forms the set of the negative roots of $\Phi$.

The set $\Delta$ of the simple roots introduces an order relation on $\Phi^+$ defined as follows: for
$\theta_1,\theta_2\in\Phi^+$, we write $\theta_1\geq\theta_2$
if $\theta_1\theta_2^{-1}\neq1$ is a product of non-negative integer
powers of the simple roots in $\Delta$. It follows that, with respect to this ordering,
$\chi_1^2$ is the highest root and $\chi_1\chi_2$ is the
second highest root. A computation shows that the one-parameter unipotent
subgroups of $\mathrm{Sp}_4$ associated to the highest and the second-highest roots, denoted by
$U_{\chi_1^2}$ and $U_{\chi_1\chi_2}$, respectively, are given by
\[
U_{\chi_1^2}=
\left\{
\begin{pmatrix}
1&0&0&c\\
0&1&0&0\\
0&0&1&0\\
0&0&0&1
\end{pmatrix}
:c\in \mathbb{Q}
\right\}
\text{ and }
U_{\chi_1\chi_2}=
\left\{
\begin{pmatrix}
1&0&c&0\\
0&1&0&\frac{\lambda_1}{\lambda_2}c\\
0&0&1&0\\
0&0&0&1
\end{pmatrix}
:c\in \mathbb{Q}
\right\}.
\]

We now state the arithmeticity criterion of Venkataramana \cite[Theorem 3.5]{V87} in a way we use it for showing arithmeticity of a Zariski dense subgroup $\Gamma$ of $\Sp_4(\mathbb{Z})$.

\begin{theorem}\label{venkataramana criterion}\cite[Theorem 3.5]{V87}
    If  $\Gamma\subseteq\Sp_4(\mathbb{Z})$ is a Zariski dense subgroup of $\Sp_4$ and intersects the above unipotent subgroups $U_{\chi_1^2}$ and $U_{\chi_1\chi_2}$, associated to the highest root ${\chi_1^2}$ and the second highest root ${\chi_1\chi_2}$ non-trivially, then $\Gamma$ has finite index in $\Sp_4(\mathbb{Z})$; in particular, the subgroup $\Gamma$ is an arithmetic subgroup of $\Sp_4$.
\end{theorem} 

In this paper, we consider $\Gamma=\Gamma(\mathcal{P})=\operatorname{Mon}(\mathcal{P})$ for double octic operators $\mathcal{P}$. Each $\Gamma$ is a subgroup of $\Sp_4(\mathbb{Z})$ (by Observation \ref{ob:1}). It is also Zariski dense (see \cite[Theorem 2]{orphan2} for the orphan cases in Section \ref{sec:orphan}, and a similar argument applies to the MUM cases in Section \ref{sec:MUM}). Thus to show the arithmeticity of $\Gamma$, it is enough to show that it contains two non-trivial unipotent elements: one from $U_{\chi_1^2}$ and the other from $U_{\chi_1\chi_2}$.

Proof of Theorem \ref{th:main} is divided in two cases. Following Zudilin, we call a differential operator an \emph{orphan operator} if it does not have a MUM singularity. Otherwise we say that it is a \emph{MUM operator}. In Section \ref{sec:MUM} we consider monodromy groups of MUM operators, and Section \ref{sec:orphan} covers the orphan cases.

\section{Arithmeticity of MUM monodromy groups using Venkataramana's criterion}\label{sec:MUM}

In this section, we write a proof of the arithmeticity of the MUM cases, using Theorem \ref{venkataramana criterion}. For the first operator we give a detailed explanation by showing all the intermediate words in the generators $A$ and $B$ which lead us to apply some matrix operations keeping the structure of the desired highest and second highest unipotent elements as per Theorem \ref{venkataramana criterion} in mind. For other examples, we get the desired highest and second highest unipotent elements exactly the same way and this is why we just write the words but not their matrix presentation to make this article a little shorter.

Let $\mathcal{P}$ be a MUM operator with maximally unipotent monodromy at $0$, and set
$$
M_d:=\begin{pmatrix}
1&0&0&0\\
1&1&0&0\\
0&d&1&0\\
0&0&1&1
\end{pmatrix},\ 
T_k:=\begin{pmatrix}
0&-1&0&0\\
-1&0&0&0\\
0&-d&-1&0\\
0&k&1&1\\
\end{pmatrix}\ 
M_{d,k}':=\begin{pmatrix}
1&1&0&0\\
0&1&0&0\\
d&d&1&0\\
0&-k&-1&1
\end{pmatrix},\ 
J_0:=\begin{pmatrix}
0&0&1&0\\
0&0&0&1\\
-1&0&0&0\\
0&-1&0&0\\
\end{pmatrix}\qquad
$$
Generalized version of the construction by Doran and Morgan (see \cite{Doran-Morgan,coeff}) gives a $\mathbb{Q}$-basis of $\operatorname{Sol}_b(\mathcal{P})$ in which local monodromy at $0$ is $M_d$ for some $0\neq d\in\mathbb{Z}$. In the Appendix, we give the generators of $\operatorname{Mon}(\mathcal{P})$ in such basis. For some $k\in\mathbb{Z}$, conjugating by $T_k$ brings these generators into $\mathrm{Sp}_{J_0}(\mathbb{Q})$ (see \cite{cny,Hofmann-van Straten,orphan2}), and local monodromy at $0$ is $M'_{d,k}=T_kM_dT_k^{-1}$.

Let $\{e_1,e_2,e_3,e_4\}$ be the standard basis of $\mathbb{Q}^4$. In the proof below, we use a further change of basis, given by the matrix $T$. It has the property that $T^tJ_0T=J$ is anti-diagonal and the generating matrices with respect to the new basis $\{Te_1,Te_2,Te_3,Te_4\}$ have integer entries. Just to avoid the repetition of the matrix presentations, we write only the matrices of generators of $\Gamma=\operatorname{Mon}(\mathcal{P})$, with respect to the $J_0$-symplectic basis, and the change of basis matrix $T$. 

\subsection{Arithmeticity for $[5]_{\mathrm{R}}$} With respect to the standard basis of $\Q^4$, the monodromy group $\Gamma$ is generated by the matrices 

$$A_0=\begin{pmatrix}
1 & 1 & 0 & 0 \\
0 & 1 & 0 & 0 \\
4 & 4 & 1 & 0 \\
0 & -4 & -1 & 1
\end{pmatrix},\quad
B_0=\begin{pmatrix}
1 & 0 & 0 & 0 \\
0 & 1 & 0 & 1 \\
0 & 0 & 1 & 0 \\
0 & 0 & 0 & 1
\end{pmatrix}.$$

We obtain that the monodromy group $\Gamma=\langle A_0,B_0\rangle$ preserves the symplectic form whose matrix form, written with respect to the standard basis, is

$$J_0=\begin{pmatrix}
	0 & I_2 \\ -I_2 & 0
\end{pmatrix}$$
where $I_2$ is the $2$ by $2$ identity matrix.

To apply Venkataramana's arithmeticity criterion Theorem \ref{venkataramana criterion} we need to transform $J_0$ to its anti-diagonal form $J$, and we do this by transforming the standard basis to a new basis of $\Q^4$ using the change of basis matrix

$$T=\begin{pmatrix}
0 & 0 & 0 & 1 \\
0 & 0 & 1 & 0 \\
1 & 0 & 0 & 0 \\
0 & 1 & 0 & 0
\end{pmatrix}\quad \mbox{such that}\quad
J=T^tJ_0T=\begin{pmatrix}
0 & 0 & 0 & -1 \\
0 & 0 & -1 & 0 \\
0 & 1 & 0 & 0 \\
1 & 0 & 0 & 0
\end{pmatrix}.$$

The change of basis matrix $T$ is chosen is such a way that the generators $A=T^{-1}A_0T$ and $B=T^{-1}B_0T$, written with respect to the new basis, also have integral entries. A computation shows that

$$A=\begin{pmatrix}
1 & 0 & 4 & 4 \\
-1 & 1 & -4 & 0 \\
0 & 0 & 1 & 0 \\
0 & 0 & 1 & 1
\end{pmatrix},\quad 
B=\begin{pmatrix}
1 & 0 & 0 & 0 \\
0 & 1 & 0 & 0 \\
0 & 1 & 1 & 0 \\
0 & 0 & 0 & 1
\end{pmatrix}.$$ 

The monodromy group $\Gamma$, with respect to the new basis, is generated by the above matrices $A$ and $B$, and $\Gamma\subseteq\Sp_4(\Z)$. 

To compute the required unipotent elements in $\Gamma$, as per Theorem \ref{venkataramana criterion}, we consider the following words in $A$ and $B$:
$$w_1:=BA,\quad w_2:=w_1^{-5}Bw_1^5,\quad w_3:=w_1^{3}Bw_1^{-3},\quad w_4:=B^{-1}w_3Bw_2^{-1}, \quad w_5:=Bw_4B^{-1},\quad w_6:=[w_5,w_4],$$ $$w_7:=[B^{-1},w_4]^{-2},\quad w_8:=w_6w_7B^{-64},\quad w_9:=[B^{-1},w_1]B(w_1^{-7}Bw_1^7)^{-1},\quad w_{10}:=w_4w_9^{-1}B^{48},$$ $$w_{11}:=w_5w_9^{-1}B^{272}w_{10}^{-5}w_8,\quad
w_{12}:=[A,w_{11}],\quad w_{13}:=[w_{11},A^{-1}]$$
where $[g,h]$ denotes the commutator $ghg^{-1}h^{-1}$ of $g$ and $h$.

The above words are the following matrices:
$$w_1=\begin{pmatrix}
1 & 0 & 4 & 4 \\
-1 & 1 & -4 & 0 \\
-1 & 1 & -3 & 0 \\
0 & 0 & 1 & 1
\end{pmatrix}, \quad
w_2=\begin{pmatrix}
-7 & -24 & -32 & -64 \\
-4 & -11 & -16 & -32 \\
3 & 9 & 13 & 24 \\
1 & 3 & 4 & 9
\end{pmatrix}, \quad
w_3=\begin{pmatrix}
9 & -40 & 32 & -64 \\
-4 & 21 & -16 & 32 \\
-5 & 25 & -19 & 40 \\
1 & -5 & 4 & -7
\end{pmatrix},$$
$$w_4=\begin{pmatrix}
17 & 16 & 64 & 0 \\
0 & 17 & 0 & 64 \\
-4 & -8 & -15 & -16 \\
0 & -4 & 0 & -15
\end{pmatrix}, \quad
w_5=\begin{pmatrix}
17 & -48 & 64 & 0 \\
0 & 17 & 0 & 64 \\
-4 & 24 & -15 & 48 \\
0 & -4 & 0 & -15
\end{pmatrix}, \quad
w_6=\begin{pmatrix}
1 & -2048 & 0 & -8192 \\
0 & 1 & 0 & 0 \\
0 & 512 & 1 & 2048 \\
0 & 0 & 0 & 1
\end{pmatrix},$$
$$w_7=\begin{pmatrix}
1 & 1920 & 0 & 8192 \\
0 & 1 & 0 & 0 \\
0 & -448 & 1 & -1920 \\
0 & 0 & 0 & 1
\end{pmatrix}, \quad
w_8=\begin{pmatrix}
1 & -128 & 0 & 0 \\
0 & 1 & 0 & 0 \\
0 & 0 & 1 & 128 \\
0 & 0 & 0 & 1
\end{pmatrix}, \quad
w_9=\begin{pmatrix}
17 & 64 & 64 & 128 \\
0 & 17 & 0 & 64 \\
-4 & -24 & -15 & -64 \\
0 & -4 & 0 & -15
\end{pmatrix},$$
$$w_{10}=\begin{pmatrix}
1 & 208 & 0 & 896 \\
0 & 1 & 0 & 0 \\
0 & 0 & 1 & -208 \\
0 & 0 & 0 & 1
\end{pmatrix}, \quad
w_{11}=\begin{pmatrix}
1 & 0 & 0 & 512 \\
0 & 1 & 0 & 0 \\
0 & 0 & 1 & 0 \\
0 & 0 & 0 & 1
\end{pmatrix}, \quad
w_{12}=\begin{pmatrix}
1 & 0 & -512 & 0 \\
0 & 1 & 512 & -512 \\
0 & 0 & 1 & 0 \\
0 & 0 & 0 & 1
\end{pmatrix},$$
$$w_{13}=\begin{pmatrix}
1 & 0 & -512 & 0 \\
0 & 1 & -512 & -512 \\
0 & 0 & 1 & 0 \\
0 & 0 & 0 & 1
\end{pmatrix}.$$

The required highest and second highest unipotent elements, as per Theorem \ref{venkataramana criterion}, are
$$w_{h}=w_{11}=\begin{pmatrix}
1 & 0 & 0 & 512 \\
0 & 1 & 0 & 0 \\
0 & 0 & 1 & 0 \\
0 & 0 & 0 & 1
\end{pmatrix}, \quad
w_{sh}=w_{12}w_{13}=\begin{pmatrix}
1 & 0 & -1024 & 0 \\
0 & 1 & 0 & -1024 \\
0 & 0 & 1 & 0 \\
0 & 0 & 0 & 1
\end{pmatrix}.$$

\subsection{Arithmeticity for $[20]_{\mathrm{R}}$} In this case, the generators $A_0,B_0,C_0$ and the change of basis matrix $T$ are 
$$A_0=\begin{pmatrix}
1 & 1 & 0 & 0 \\
0 & 1 & 0 & 0 \\
16 & 16 & 1 & 0 \\
0 & -4 & -1 & 1
\end{pmatrix},
B_0=\begin{pmatrix}
1 & 0 & 0 & 0 \\
0 & 1 & 0 & 1 \\
0 & 0 & 1 & 0 \\
0 & 0 & 0 & 1
\end{pmatrix},
C_0=\begin{pmatrix}
9 & -3 & -3/4 & -1/2 \\
24 & -9 & -5/2 & -3 \\
48 & -16 & -3 & 0 \\
-32 & 12 & 3 & 3
\end{pmatrix},
T=\begin{pmatrix}
0 & 0 & 1/2 & 0 \\
0 & 0 & 0 & 1 \\
0 & -2 & 0 & 0 \\
1 & 0 & 0 & 0
\end{pmatrix}.$$
The monodromy group $\Gamma$, with respect to the new basis, is generated by the matrices $A=T^{-1}A_0T$, $B=T^{-1}B_0T$ and $C=T^{-1}C_0T$. Now we consider the words  
$$w_1:=[A^{-1},C^2],\ w_2:=[C^{-2},A^{-1}],\ w_3:=w_1Bw_1^{-1},\ w_4:=w_2^{-1}B^{-1}w_2,\ w_5:=w_3w_4^{-1}B^{-2},\ w_6:=A^{-1}w_5A,$$ $$w_7:=w_1Bw_1,\ w_8:=[C^2,A^{-1}],\  w_9:=w_8Bw_8,\ w_{10}:=w_7w_9^{-1},\
w_{11}:= [w_6,w_{10}],\ w_{12}:=w_{11}w_{10}^{-4608}$$
and get that the words $w_{h}:=[w_{12},w_{10}]$ and $w_{sh}:=w_h^{782931197952}w_{12}^{339738624}$ are, respectively, the desired highest and second highest unipotent elements.

\subsection{Arithmeticity for $[94]_{\mathrm{R}}$} In this case, the generators $A_0,B_0,C_0, F_0$ and the change of basis matrix $T$ are 
$$A_0=\begin{pmatrix}
	1 & 1 & 0 & 0 \\
	0 & 1 & 0 & 0 \\
	16 & 16 & 1 & 0 \\
	0 & 0 & -1 & 1
\end{pmatrix}, \quad
B_0=\begin{pmatrix}
	1 & 0 & 0 & 0 \\
	0 & 1 & 0 & 1 \\
	0 & 0 & 1 & 0 \\
	0 & 0 & 0 & 1
\end{pmatrix},\quad 
C_0=\begin{pmatrix}
	1 & 0 & 0 & 0 \\
	0 & 5 & 0 & 1 \\
	0 & 0 & 1 & 0 \\
	0 & -16 & 0 & -3
\end{pmatrix},$$
$$F_0=\begin{pmatrix}
	13 & -3 & -5/4 & 1 \\
	8 & -3 & -1 & 0 \\
	80 & -16 & -7 & 8 \\
	-64 & 20 & 7 & -3
\end{pmatrix}, \quad
T=\begin{pmatrix}
	0 & 1/4 & 0 & 0 \\
	1 & 0 & 0 & 0 \\
	0 & 0 & 1 & 0 \\
	0 & 0 & 0 & 1
\end{pmatrix}.$$
The monodromy group $\Gamma$, with respect to the new basis, is generated by the matrices $A=T^{-1}A_0T$, $B=T^{-1}B_0T$, $C=T^{-1}C_0T$ and $F=T^{-1}F_0T$. Now we consider the words  
$$w_1:=A^{-1}BA,\quad w_2:=CA^{-1}C^{-1},\quad w_3:=w_2Bw_2^{-1}, \quad w_4:=w_1^{-9}w_3$$
and get that the words $w_{h}:=B$ and $w_{sh}:=B^{8}w_4$ are, respectively, the desired highest and second highest unipotent elements.

\subsection{Arithmeticity for $[95]_{\mathrm{R}}$} In this case, the generators $A_0,B_0,C_0$ and the change of basis matrix $T$ are 
$$A_0=\begin{pmatrix}
	1 & 1 & 0 & 0 \\
	0 & 1 & 0 & 0 \\
	96 & 96 & 1 & 0 \\
	0 & 0 & -1 & 1
\end{pmatrix},
B_0=\begin{pmatrix}
	1 & 0 & 0 & 1/6 \\
	8 & -1 & -1/6 & -1/2 \\
	0 & 0 & 1 & 8 \\
	0 & 0 & 0 & -1
\end{pmatrix},
C_0=\begin{pmatrix}
	1 & 2 & 1/24 & 0 \\
	0 & 1 & 0 & 0 \\
	0 & 0 & 1 & 0 \\
	0 & -96 & -2 & 1
\end{pmatrix},
T=\begin{pmatrix}
	0 & 1/2 & 0 & 0 \\
	1/2 & 0 & 0 & 0 \\
	0 & 0 & 12 & 0 \\
	0 & 0 & 0 & 3
\end{pmatrix}.$$
The monodromy group $\Gamma$, with respect to the new basis, is generated by the matrices $A=T^{-1}A_0T$, $B=T^{-1}B_0T$ and $C=T^{-1}C_0T$. Now we consider the words  
$$w_1:=A^{-1}B^{-1}A,\quad w_2:=[B^{-2},A^{-1}],\quad w_3:=w_1w_2w_1^{-1},\quad w_4:=w_2^{99}w_3$$
and get that the words $w_{h}:=B^2$ and $w_{sh}:=B^{160}w_4$ are, respectively, the desired highest and second highest unipotent elements.

\subsection{Arithmeticity for $[99]_{\mathrm{R}}$}\label{ssec:99} In this case, the generators $A_0,B_0$ and the change of basis matrix $T$ are 
$$A_0=\begin{pmatrix}
	1 & 1 & 0 & 0 \\
	0 & 1 & 0 & 0 \\
	8 & 8 & 1 & 0 \\
	0 & 0 & -1 & 1
\end{pmatrix},\quad
B_0=\begin{pmatrix}
	1 & 0 & 0 & 1/2 \\
	2 & -1 & -1/2 & -1/2 \\
	0 & 0 & 1 & 2 \\
	0 & 0 & 0 & -1
\end{pmatrix}, \quad
T=\begin{pmatrix}
	0 & 1/2 & 0 & 0 \\
	1/2 & 0 & 0 & 0 \\
	0 & 0 & 1 & 0 \\
	0 & 0 & 0 & 1
\end{pmatrix}.$$
The monodromy group $\Gamma$, with respect to the new basis, is generated by the matrices $A=T^{-1}A_0T$ and $B=T^{-1}B_0T$. Now we consider the words  
$$w_1:=A^{-1}B^2A,\ w_2:=A^{-1}BA,\ w_3:=B^{-2}A^{-1}B^2,\ w_4:=[w_3^{-1},w_2^{-1}],\
w_5:=w_4^{-1}w_1w_4,\ w_6:=w_1^{-12769}w_5$$
and get that the words $w_{h}:=B^2$ and $w_{sh}:=B^{11088}w_6$ are, respectively, the desired highest and second highest unipotent elements.

\subsection{Arithmeticity for $[154]_{\mathrm{R}}$} In this case, the generators $A_0,B_0,C_0$ and the change of basis matrix $T$ are 
$$A_0=\begin{pmatrix}
	1 & 1 & 0 & 0 \\
	0 & 1 & 0 & 0 \\
	384 & 384 & 1 & 0 \\
	0 & 0 & -1 & 1
\end{pmatrix},\ 
B_0=\begin{pmatrix}
	1 & 0 & 0 & 1/8 \\
	32 & -1 & -1/8 & -1/2 \\
	0 & 0 & 1 & 32 \\
	0 & 0 & 0 & -1
\end{pmatrix},\ 
C_0=\begin{pmatrix}
	5 & 0 & -1/48 & 1/24 \\
	8 & -1 & -1/24 & 0 \\
	768 & 0 & -3 & 8 \\
	-384 & 48 & 2 & -1
\end{pmatrix},$$
$$T=\begin{pmatrix}
	0 & 1/6 & 0 & 0 \\
	1/3 & 0 & 0 & 0 \\
	0 & 0 & 8 & 0 \\
	0 & 0 & 0 & 8
\end{pmatrix}.$$
The monodromy group $\Gamma$, with respect to the new basis, is generated by the matrices $A=T^{-1}A_0T$, $B=T^{-1}B_0T$ and $C=T^{-1}C_0T$. Now we consider the words  
$$w_1:=A^{-1}B^{2}A,\quad w_2:=[C,B^{-2}],\quad w_3:=[w_2^{-1},A^{-1}], \quad w_4:=CB^{-2}C^{-1},$$
$$w_5:=[w_4^{-1},A^{-1}], \quad w_6:=[w_3,w_5],\quad w_7:=w_5^{-4512}w_6,\quad w_8:=w_3^{-94}w_6$$
and get that the words $w_{h}:=B^2$ and $w_{sh}:=w_7w_8^{-48}w_6^{-10179072}$ are, respectively, the desired highest and second highest unipotent elements.

\subsection{Arithmeticity for $[244]_{\mathrm{R}}$}\footnote{Maple codes were written using Gemini 3.1 Pro to find specific parabolic elements, using which we found $w_1$ and $w_2$.} In this case, the generators $A_0,B_0,C_0$ and the change of basis matrix $T$ are 
$$A_0=\begin{pmatrix}
	1 & 1 & 0 & 0 \\
	0 & 1 & 0 & 0 \\
	8 & 8 & 1 & 0 \\
	0 & -4 & -1 & 1
\end{pmatrix},  
B_0=\begin{pmatrix}
	1 & 0 & 0 & 0 \\
	0 & 1 & 0 & 1 \\
	0 & 0 & 1 & 0 \\
	0 & 0 & 0 & 1
\end{pmatrix}, 
C_0=\begin{pmatrix}
	5 & -2 & -1 & 1 \\
	-8 & 3 & 1 & -3 \\
	24 & -8 & -3 & 8 \\
	-8 & 4 & 2 & -1
\end{pmatrix},  
T=\begin{pmatrix}
	0 & 1 & 0 & 0 \\
	1 & 0 & 0 & 0 \\
	0 & 0 & 1 & 0 \\
	0 & 0 & 0 & 1
\end{pmatrix}.$$
The monodromy group $\Gamma$, with respect to the new basis, is generated by the matrices $A=T^{-1}A_0T$, $B=T^{-1}B_0T$ and $C=T^{-1}C_0T$. Now we consider the words  
$$w_1:=(AC)^2,\ w_2:=(ABA)B(ABA)^{-1},\ w_3:=(ABA)^{-1}B^{-1}(ABA),\
w_4:=w_2w_3,\ w_5:=[w_1,w_4]$$
and get that the words $w_{h}:=B$ and $w_{sh}:=B^{-2016}w_5$ are, respectively, the desired highest and second highest unipotent elements.

\subsection{Arithmeticity for $[251]_{\mathrm{R}}$} In this case, the generators $A_0,B_0,C_0,F_0,G_0$ and the change of basis matrix $T$ are 
$$A_0=\begin{pmatrix}
	1 & 1 & 0 & 0 \\
	0 & 1 & 0 & 0 \\
	32 & 32 & 1 & 0 \\
	0 & 16 & -1 & 1
\end{pmatrix}, \quad 
B_0=\begin{pmatrix}
	1 & 0 & 0 & 1/2 \\
	0 & -1 & -1/2 & -1/2 \\
	0 & 0 & 1 & 0 \\
	0 & 0 & 0 & -1
\end{pmatrix}, \quad
C_0=\begin{pmatrix}
	5 & 3 & -7/8 & 3 \\
	-8 & -5 & 1/2 & -7/2 \\
	0 & 0 & 5 & -8 \\
	0 & 0 & 3 & -5
\end{pmatrix}$$
$$ F_0= \begin{pmatrix}
	1 & 1 & 1/8 & 0 \\
	0 & 1 & 0 & 0 \\
	0 & 0 & 1 & 0 \\
	0 & -8 & -1 & 1
\end{pmatrix}, \quad
G_0=\begin{pmatrix}
	21 & 15 & 25/8 & -5/2 \\
	-16 & -11 & -5/2 & 2 \\
	-128 & -96 & -19 & 16 \\
	-96 & -72 & -15 & 13
\end{pmatrix}, \quad
T=\begin{pmatrix}
	0 & 1/2 & 0 & 0 \\
	1/2 & 0 & 0 & 0 \\
	0 & 0 & 4 & 0 \\
	0 & 0 & 0 & 1
\end{pmatrix}.$$
The monodromy group $\Gamma$, with respect to the new basis, is generated by the matrices $A=T^{-1}A_0T$, $B=T^{-1}B_0T$, $C=T^{-1}C_0T$, $F=T^{-1}F_0T$ and $G=T^{-1}G_0T$. Now we consider the words  
$$w_1:=C^{2},\quad w_2:=B^{-14}w_1,\quad w_3:=C^{-1}B^2C,\quad w_4:=B^{-350}w_3^{7}$$
and get that the words $w_{h}:=B^2$ and $w_{sh}:=w_2^{-36}w_4$ are, respectively, the desired highest and second highest unipotent elements.

\subsection{Arithmeticity for $[253]_{\mathrm{R}}$} In this case, the generators $A_0,B_0,C_0,F_0,G_0,H_0$ and the change of basis matrix $T$ are 
$$A_0=\begin{pmatrix}
	1 & 1 & 0 & 0 \\
	0 & 1 & 0 & 0 \\
	16 & 16 & 1 & 0 \\
	0 & 0 & -1 & 1
\end{pmatrix}, 
B_0=\begin{pmatrix}
	1 & 0 & 0 & 0 \\
	0 & 1 & 0 & 1 \\
	0 & 0 & 1 & 0 \\
	0 & 0 & 0 & 1
\end{pmatrix}, 
C_0=\begin{pmatrix}
	1 & 4 & 1/2 & 0 \\
	0 & 1 & 0 & 0 \\
	0 & 0 & 1 & 0 \\
	0 & -32 & -4 & 1
\end{pmatrix},
F_0= \begin{pmatrix}
	17 & -4 & -5/4 & -1/2 \\
	48 & -7 & -9/2 & -5 \\
	80 & -32 & -3 & 8 \\
	32 & 0 & -4 & -7
\end{pmatrix},$$
$$
G_0=\begin{pmatrix}
	-29 & 9 & 9/4 & 3/2 \\
	-20 & 7 & 3/2 & 1 \\
	-400 & 120 & 31 & 20 \\
	120 & -36 & -9 & -5
\end{pmatrix}, \quad
H_0=\begin{pmatrix}
	-1 & 1 & 1/4 & 1/2 \\
	-4 & 3 & 1/2 & 1 \\
	-16 & 8 & 3 & 4 \\
	8 & -4 & -1 & -1
\end{pmatrix}, \quad 
T=\begin{pmatrix}
	0 & 1/2 & 0 & 0 \\
	1 & 0 & 0 & 0 \\
	0 & 0 & 4 & 0 \\
	0 & 0 & 0 & 1
\end{pmatrix}.$$
The monodromy group $\Gamma$, with respect to the new basis, is generated by the matrices $A=T^{-1}A_0T$, $B=T^{-1}B_0T$, $C=T^{-1}C_0T$, $F=T^{-1}F_0T$, $G=T^{-1}G_0T$ and $H=T^{-1}H_0T$. Now we consider the words  
$$w_1:=A^{-1}BA,\quad w_2:=F^{2},\quad w_3:=F^{-1}BF,\quad w_4:=w_2^{-32}w_3^{5}, \quad w_5:=[w_4,w_1]$$
and get that the words $w_{h}:=B$ and $w_{sh}:=B^{-25280}w_5$ are, respectively, the desired highest and second highest unipotent elements.

\subsection{Arithmeticity for $[254]_{\mathrm{R}}$} In this case, the generators $A_0,B_0,C_0,F_0,G_0$ and the change of basis matrix $T$ are 
$$A_0=\begin{pmatrix}
	1 & 1 & 0 & 0 \\
	0 & 1 & 0 & 0 \\
	64 & 64 & 1 & 0 \\
	0 & -16 & -1 & 1
\end{pmatrix}, \quad 
B_0=\begin{pmatrix}
	1 & 0 & 0 & 0 \\
	0 & 1 & 0 & 1 \\
	0 & 0 & 1 & 0 \\
	0 & 0 & 0 & 1
\end{pmatrix}, \quad
C_0=\begin{pmatrix}
	13 & -2 & -1/2 & -2 \\
	-16 & 1 & 0 & -3 \\
	560 & -80 & -19 & -64 \\
	-48 & 8 & 2 & 9
\end{pmatrix},$$
$$F_0= \begin{pmatrix}
	-79 & 12 & 2 & 4 \\
	-160 & 25 & 4 & 8 \\
	-3200 & 480 & 81 & 160 \\
	480 & -72 & -12 & -23
\end{pmatrix}, \quad
G_0=\begin{pmatrix}
	-47 & 8 & 1 & 1 \\
	-48 & 9 & 1 & 1 \\
	-2304 & 384 & 49 & 48 \\
	384 & -64 & -8 & -7
\end{pmatrix},\quad
T=\begin{pmatrix}
0 & 0 & 1/2 & 0 \\
0 & 0 & 0 & 1 \\
0 & 1 & 0 & 0 \\
1 & 0 & 0 & 0
\end{pmatrix}.$$
The monodromy group $\Gamma$, with respect to the new basis, is generated by the matrices $A=T^{-1}A_0T$, $B=T^{-1}B_0T$, $C=T^{-1}C_0T$,$F=T^{-1}F_0T$ and $G=T^{-1}G_0T$. Now we consider the words  
$$w_1:=F^{-1}C^{-1}FCF,\quad w_2:=G^{-1}F^{-9}G,\quad w_3:=w_2w_1,\quad w_4:=A^{-1}G^{-1}FGA,$$
$$w_5:=[w_3,w_4], \quad w_6:=w_3^{6144}w_5^{48}, \quad w_7:= w_3^{128}w_5$$
and get that the words $w_{h}:=w_7^{-48}w_6$ and $w_{sh}:=w_h^{-608751616}w_7^{1362578374656}$ are, respectively, the desired highest and second highest unipotent elements.

\subsection{Arithmeticity for $[255]_{\mathrm{R}}$} In this case, the generators $A_0,B_0,C_0,F_0,G_0$ and the change of basis matrix $T$ are 
$$A_0=\begin{pmatrix}
	1 & 1 & 0 & 0 \\
	0 & 1 & 0 & 0 \\
	320 & 320 & 1 & 0 \\
	0 & -48 & -1 & 1
\end{pmatrix}, \quad
B_0=\begin{pmatrix}
	1 & 0 & 0 & 1/8 \\
	20 & -1 & -1/8 & -1/2 \\
	0 & 0 & 1 & 20 \\
	0 & 0 & 0 & -1
\end{pmatrix}, \quad
C_0=\begin{pmatrix}
	13 & 0 & -1/8 & 1/4 \\
	-32 & -3 & 1/4 & -3/4 \\
	1408 & 128 & -11 & 32 \\
	128 & 64 & 0 & 5
\end{pmatrix},$$
$$ F_0= \begin{pmatrix}
	-7 & 1 & 1/16 & -1/8 \\
	16 & -1 & -1/8 & 1/4 \\
	-1024 & 128 & 9 & -16 \\
	128 & -16 & -1 & 3
\end{pmatrix}, \quad
G_0=\begin{pmatrix}
	-3 & 1 & 1/16 & -1/8 \\
	8 & -1 & -1/8 & 1/4 \\
	-256 & 64 & 5 & -8 \\
	64 & -16 & -1 & 3
\end{pmatrix}, \quad
T=\begin{pmatrix}
	0 & 1/4 & 0 & 0 \\
	1/4 & 0 & 0 & 0 \\
	0 & 0 & 8 & 0 \\
	0 & 0 & 0 & 4
\end{pmatrix}.$$
The monodromy group $\Gamma$, with respect to the new basis, is generated by the matrices $A=T^{-1}A_0T$, $B=T^{-1}B_0T$, $C=T^{-1}C_0T$, $F=T^{-1}F_0T$ and $G=T^{-1}G_0T$. Now we consider the words  
$$w_1:=AF^{-1}B^{2}FA^{-1},\quad w_2:=[B,w_1],\quad w_3:=FA^{-1}B^2AF^{-1},\quad w_4:=[B,w_3], \quad w_5:=w_2w_4^{20}$$
and get that the words $w_{h}:=B^2$ and $w_{sh}:=B^{-615200}w_5$ are, respectively, the desired highest and second highest unipotent elements.

\subsection{Arithmeticity for $[256]_{\mathrm{R}}$} In this case, the generators $A_0,B_0,C_0$ and the change of basis matrix $T$ are 
$$A_0=\begin{pmatrix}
	1 & 1 & 0 & 0 \\
	0 & 1 & 0 & 0 \\
	32 & 32 & 1 & 0 \\
	0 & 0 & -1 & 1
\end{pmatrix},
B_0=\begin{pmatrix}
	1 & 0 & 0 & 1/4 \\
	4 & -1 & -1/4 & -1/2 \\
	0 & 0 & 1 & 4 \\
	0 & 0 & 0 & -1
\end{pmatrix}, 
C_0=\begin{pmatrix}
	-11 & 4 & 1/2 & 1/2 \\
	-12 & 5 & 1/2 & 1/2 \\
	-288 & 96 & 13 & 12 \\
	96 & -32 & -4 & -3
\end{pmatrix},$$
$$T=\begin{pmatrix}
	0 & 1/4 & 0 & 0 \\
	1/4 & 0 & 0 & 0 \\
	0 & 0 & 1 & 0 \\
	0 & 0 & 0 & 1
\end{pmatrix}.$$
The monodromy group $\Gamma$, with respect to the new basis, is generated by the matrices $A=T^{-1}A_0T$, $B=T^{-1}B_0T$ and $C=T^{-1}C_0T$. Now we consider the words  
$$w_1:=A^{-1}B^{2}A,\quad w_2:=A^{-1}BA,\quad w_3:=w_2B^{2}w_2^{-1},\quad w_4:=w_1^{-36}w_3$$
and get that the words $w_{h}:=B^2$ and $w_{sh}:=B^{22}w_4$ are, respectively, the desired highest and second highest unipotent elements.

\subsection{Arithmeticity for $[257]_{\mathrm{R}}$} In this case, the generators $A_0,B_0,C_0$ and the change of basis matrix $T$ are 
$$A_0=\begin{pmatrix}
	1 & 1 & 0 & 0 \\
	0 & 1 & 0 & 0 \\
	160 & 160 & 1 & 0 \\
	0 & -32 & -1 & 1
\end{pmatrix},
B_0=\begin{pmatrix}
	1 & 0 & 0 & 1/8 \\
	10 & -1 & -1/8 & -1/2 \\
	0 & 0 & 1 & 10 \\
	0 & 0 & 0 & -1
\end{pmatrix},
C_0=\begin{pmatrix}
	-13 & 2 & 1/8 & 1/4 \\
	-28 & 5 & 1/4 & 1/2 \\
	-1568 & 224 & 15 & 28 \\
	224 & -32 & -2 & -3
\end{pmatrix},$$
$$T=\begin{pmatrix}
	0 & 1/2 & 0 & 0 \\
	1/2 & 0 & 0 & 0 \\
	0 & 0 & 4 & 0 \\
	0 & 0 & 0 & 4
\end{pmatrix}.$$
The monodromy group $\Gamma$, with respect to the new basis, is generated by the matrices $A=T^{-1}A_0T$, $B=T^{-1}B_0T$ and $C=T^{-1}C_0T$. Now we consider the words  
$$w_1:=A^{-1}CA,\ w_2:=B^{-1}w_1^{-1}B,\ w_3:=w_1w_2,\ w_4:=w_1B^{-1}w_1^{-1},$$
$$w_5:=ABCB^{-1}A^{-1},\ w_6:=[w_5^{-1},w_4],\ w_7:=w_3^{-21}w_6$$
and get that the words $w_{h}:=B^2$ and $w_{sh}:=B^{22800}w_7$ are, respectively, the desired highest and second highest unipotent elements.

\subsection{Arithmeticity for $[262]_{\mathrm{R}}$} In this case, the generators $A_0,B_0,C_0,F_0$ and the change of basis matrix $T$ are 
$$A_0=\begin{pmatrix}
	1 & 1 & 0 & 0 \\
	0 & 1 & 0 & 0 \\
	1120 & 1120 & 1 & 0 \\
	0 & -168 & -1 & 1
\end{pmatrix}, \quad 
B_0=\begin{pmatrix}
	1 & 0 & 0 & 1/14 \\
	40 & -1 & -1/14 & -1/2 \\
	0 & 0 & 1 & 40 \\
	0 & 0 & 0 & -1
\end{pmatrix}, \quad
C_0=\begin{pmatrix}
	-3 & 2 & 1/56 & 0 \\
	20 & -5 & -1/14 & 1/14 \\
	-2016 & 784 & 9 & -4 \\
	-112 & -56 & 0 & -1
\end{pmatrix},$$
$$F_0=\begin{pmatrix}
	-11 & 0 & 1/56 & 1/14 \\
	4 & -1 & 0 & 1/14 \\
	-10976 & 112 & 17 & 60 \\
	1456 & -56 & -2 & -5
\end{pmatrix}, \quad
T=\begin{pmatrix}
	0 & 1 & 0 & 0 \\
	1 & 0 & 0 & 0 \\
	0 & 0 & 56 & 0 \\
	0 & 0 & 0 & 14
\end{pmatrix}.$$
The monodromy group $\Gamma$, with respect to the new basis, is generated by the matrices $A=T^{-1}A_0T$, $B=T^{-1}B_0T$, $C=T^{-1}C_0T$ and $F=T^{-1}F_0T$. Now we consider the words  
$$w_1:=A^{-1}C^{-1}B^2CA,\quad w_2:=[B^{-1},w_1],\quad w_3:=A^{-1}F^{-1}B^{-2}FA,\quad
w_4:=[B^{-1},w_3], \quad w_5:=w_4^{17}w_2^{259}$$
and get that the words $w_{h}:=B^2$ and $w_{sh}:=B^{-9926243968}w_5$ are, respectively, the desired highest and second highest unipotent elements.

\subsection{Arithmeticity for $[274]_{\mathrm{R}}$}\footnote{A Maple code was written using Gemini 3.1 Pro to find specific parabolic element, using which we found $w_2$.} In this case, the generators $A_0,B_0,C_0, F_0$ and the change of basis matrix $T$ are 
$$A_0=\begin{pmatrix}
	1 & 1 & 0 & 0 \\
	0 & 1 & 0 & 0 \\
	4 & 4 & 1 & 0 \\
	0 & 0 & -1 & 1
\end{pmatrix}, \quad
B_0=\begin{pmatrix}
	1 & 0 & 0 & 0 \\
	0 & 1 & 0 & 1 \\
	0 & 0 & 1 & 0 \\
	0 & 0 & 0 & 1
\end{pmatrix}, \quad
C_0=\begin{pmatrix}
	1 & 4 & 1 & 0 \\
	0 & 1 & 0 & 0 \\
	0 & 0 & 1 & 0 \\
	0 & -16 & -4 & 1
\end{pmatrix},$$ $$F_0=\begin{pmatrix}
	15 & -10 & -5 & 8 \\
	-8 & 5 & 2 & -5 \\
	20 & -12 & -5 & 12 \\
	-28 & 20 & 10 & -15
\end{pmatrix}, \quad
T=\begin{pmatrix}
	0 & 1 & 0 & 0 \\
	1 & 0 & 0 & 0 \\
	0 & 0 & 1 & 0 \\
	0 & 0 & 0 & 1
\end{pmatrix}.$$
The monodromy group $\Gamma$, with respect to the new basis, is generated by the matrices $A=T^{-1}A_0T$, $B=T^{-1}B_0T$, $C=T^{-1}C_0T$ and $F=T^{-1}F_0T$. Now we consider the words  
$$w_1:=A^{-1}BA,\quad w_2:=(ACF)^2,\quad w_3:=w_1^9w_2$$
and get that the words $w_{h}:=B$ and $w_{sh}:=B^{17}w_3$ are, respectively, the desired highest and second highest unipotent elements.

\section{Arithmeticity of orphan monodromy groups using Venkataramana's criterion}\label{sec:orphan}

The Doran-Morgan construction of a $J_0$-symplectic basis of solutions does not apply to orphan operators. In \cite{orphan2}, for each orphan operator an explicit $J_0$-symplectic basis was found, and the corresponding monodromy matrices are given. Below, we use the same matrices. The monodromy group $\Gamma=\operatorname{Mon}(\mathcal{P})$, with respect to the basis obtained by applying the change of basis matrix $T$ on the standard basis of $\Q^4$, preserves an anti-diagonal symplectic form $T^TJ_0T=J$ and its arithmeticity is proved using Venkataramana's arithmeticity criterion, Theorem \ref{venkataramana criterion}.

As arithmeticity for $[250]_\mathrm{R}$ was already known by \cite[Theorem 4]{orphan2}, we do not consider this operator.

\subsection{Arithmeticity for $[33]_\mathrm{R}$} In this case, the generators $M_0,M_1,M_2$ and the change of basis matrix $T$ are 
$$M_0=\begin{pmatrix}
	1 & 0 & 0 & 0 \\
	1 & 1 & 0 & 0 \\
	0 & 0 & 1 & 0 \\
	0 & 0 & 1 & 1
\end{pmatrix},\
M_1=\begin{pmatrix}
	-1 & -4 & -24 & 16 \\
	0 & 2 & 2 & 4 \\
	0 & -1 & -1 & -4 \\
	0 & -1/4 & -1/2 & 0
\end{pmatrix},\ M_2=\begin{pmatrix}
	1 & 0 & 0 & 0 \\
	0 & 1 & 0 & 0 \\
	-1/2 & 1 & 1 & 12 \\
	0 & 0 & 0 & 1
\end{pmatrix},\
T=\begin{pmatrix}
	0 & -16 & 96 & -32 \\
	0 & -8 & 0 & 0 \\
	16 & 4 & -8 & 0 \\
	0 & 0 & 4 & 0
\end{pmatrix}.$$
The monodromy group $\Gamma$, with respect to the new basis, is generated by the matrices $A=T^{-1}M_0T,\ B=T^{-1}M_1T$ and $C=T^{-1}M_2T$. Now we consider the words
$$w_1:=AB^{-2}A^{-1},\quad w_2:=[B^{-2},C^{-1}A],\quad w_3:=B^2C^{-1}w_2w_1C,\quad w_4:=w_2^{-16}w_3,\quad w_5:=B^2C^{-1}w_1w_2C$$
and get that the words $w_{h}:=C$ and $w_{sh}:=w_5^{-16}w_4$ are, respectively, the desired highest and second highest unipotent elements.

\subsection{Arithmeticity for $[97]_\mathrm{R}$} In this case, the generators $M_{-2},M_{-1},M_0$ and the change of basis matrix $T$ are 
$$M_{-2}=\begin{pmatrix}
	1 & 4 & -16 & 0 \\
	0 & 1 & 0 & 0 \\
	0 & 0 & 1 & 0 \\
	0 & 0 & 0 & 1
\end{pmatrix},\
M_{-1}=\begin{pmatrix}
	1 & 0 & 0 & 0 \\
	1 & 1 & 0 & 0 \\
	0 & 0 & 1 & 0 \\
	0 & 0 & 1 & 1
\end{pmatrix},\
M_0=\begin{pmatrix}
	-3 & 0 & 0 & -32 \\
	2 & 1 & 0 & 16 \\
	-1/2 & 1 & -1 & -8 \\
	1/4 & 0 & 0 & 3
\end{pmatrix},\
T=\begin{pmatrix}
	16 & 0 & 0 & 0 \\
	0 & 8 & 0 & 4 \\
	0 & 2 & 0 & 0 \\
	0 & 0 & 1 & 0
\end{pmatrix}.$$
The monodromy group $\Gamma$, with respect to the new basis, is generated by the matrices $A=T^{-1}M_{-2}T,\ B=T^{-1}M_{-1}T$ and $C=T^{-1}M_0T$. Now we consider the words 
$$w_1:=C^{2}B^{8},\quad w_2:=w_1Aw_1^{-1},\quad w_3:=B^8C^{2},\quad w_4:=w_3^{-1}Aw_3$$
and get that the words $w_{h}:=A$ and $w_{sh}:=w_2^{-1}w_4$ are, respectively, the desired highest and second highest unipotent elements. 

\subsection{Arithmeticity for $[152]_\mathrm{R}$} In this case, the generators $M_{-1},M_0,M_1$ and the change of basis matrix $T$ are 
$$M_{-1}=\begin{pmatrix}
	1 & 0 & 0 & 0 \\
	1 & 1 & 0 & 0 \\
	0 & 0 & 1 & 0 \\
	0 & 0 & 1 & 1
\end{pmatrix}, 
M_0=\begin{pmatrix}
	-1 & -4 & 32 & -64 \\
	0 & 1 & 0 & 0 \\
	0 & 1/2 & -1 & 0 \\
	0 & 1/8 & -1/2 & 1
\end{pmatrix},
M_1=\begin{pmatrix}
	-3 & 0 & 0 & -128 \\
	1 & 1 & 0 & 32 \\
	-1/4 & 1 & -1 & -16 \\
	1/16 & 0 & 0 & 3
\end{pmatrix},
T=\begin{pmatrix}
	32 & 0 & 0 & 0 \\
	0 & 8 & 0 & 8 \\
	0 & 2 & 0 & 0 \\
	0 & 0 & 1 & 0
\end{pmatrix}.$$
The monodromy group $\Gamma$, with respect to the new basis, is generated by the matrices $A=T^{-1}M_{-1}T,\ B=T^{-1}M_0T$ and $ C=T^{-1}M_1T$. Now we consider the words
$$w_1:=C^{2},\quad w_2:=A^4B^{2}A^{-4},\quad w_3:=w_1w_2w_1^{-1}, \quad w_4:=A^{-4}B^{-2}A^4,\quad w_5=w_1^{-1}w_4w_1$$
and get that the words $w_{h}:=B^2$ and $w_{sh}:=w_5w_3$ are, respectively, the desired highest and second highest unipotent elements.

\subsection{Arithmeticity for $[153]_\mathrm{R}$} In this case, the generators $M_{-2},M_{-1},M_0$ and the change of basis matrix $T$ are 
$$M_{-2}=\begin{pmatrix}
	-9 & 0 & 0 & -512 \\
	-25/6 & 1 & 0 & -640/3 \\
	1/6 & 1 & -1 & 112/3 \\
	5/32 & 0 & 0 & 9
\end{pmatrix}, 
M_{-1}=\begin{pmatrix}
	1 & 0 & 0 & 0 \\
	1 & 1 & 0 & 32 \\
	0 & 0 & 1 & 0 \\
	0 & -1/8 & 1 & -3
\end{pmatrix}, 
 M_0=\begin{pmatrix}
	-1 & -68 & 448 & -2368 \\
	0 & -91/3 & 470/3 & -3008/3 \\
	0 & 4/3 & -17/3 & 128/3 \\
	0 & 9/8 & -45/8 & 37
\end{pmatrix},$$ 
$$T=\begin{pmatrix}
	96 & 0 & -96 & 0 \\
	0 & 40 & -96 & 24 \\
	0 & 8 & 0 & 0 \\
	0 & 0 & 3 & 0
\end{pmatrix}.$$
The monodromy group $\Gamma$, with respect to the new basis, is generated by the matrices $A=T^{-1}M_{-2}T,\ B=T^{-1}M_{-1}T$ and $C=T^{-1}M_0T$. Now we consider the words
$$w_1:=AC^{2}A^{-1},\quad w_2:=[w_1,C],\quad w_3:=BAB^{-1},\quad w_4:=w_3C^2w_3^{-1},\quad w_5=[C,w_4],\quad  w_6:=w_2^{-133}w_5$$
and get that the words $w_{h}:=C^2$ and $w_{sh}:=w_6C^{42894432}$ are, respectively, the desired highest and second highest unipotent elements.

\subsection{Arithmeticity for $[248]_\mathrm{R}$} In this case, the generators $M_{-2},M_{-3/2},M_{-1},M_{-1/2},M_0$ and the change of basis matrix $T$ are 
$$M_{-2}=\begin{pmatrix}
	17 & 16 & 128 & 0 \\
	-8 & -7 & -64 & 0 \\
	-1 & -1 & -7 & 0 \\
	1/2 & 1/2 & 4 & 1
\end{pmatrix},\quad
M_{-3/2}=\begin{pmatrix}
	3 & 4 & 32 & 32 \\
	-1 & -1 & -16 & -16 \\
	0 & 0 & 1 & 0 \\
	0 & 0 & 0 & 1
\end{pmatrix},\quad
M_{-1}=\begin{pmatrix}
	1 & 0 & 0 & 0 \\
	1 & 1 & 0 & 0 \\
	0 & 0 & 1 & 0 \\
	0 & 0 & 1 & 1
\end{pmatrix},$$
$$M_{-1/2}=\begin{pmatrix}
	1 & 4 & 16 & 32 \\
	0 & 1 & 0 & 0 \\
	0 & 0 & 1 & 0 \\
	0 & 0 & 0 & 1
\end{pmatrix},\quad
M_0=\begin{pmatrix}
	1 & 0 & 0 & 0 \\
	0 & 1 & 0 & 0 \\
	-1/2 & 1 & 1 & 16 \\
	0 & 0 & 0 & 1
\end{pmatrix},\quad
T=\begin{pmatrix}
	0 & -64 & 256 & -32 \\
	0 & -32 & 0 & 0 \\
	8 & 8 & -16 & 0 \\
	0 & 0 & 8 & 0
\end{pmatrix}.$$
The monodromy group $\Gamma$, with respect to the new basis, is generated by the matrices $A=T^{-1}M_{-2}T,\ B=T^{-1}M_{-3/2}T,\ C=T^{-1}M_{-1}T,\ F=T^{-1}M_{-1/2}T$ and $G=T^{-1}M_0T$. Now we consider the words
$$w_1:=FBF^{-1},\quad w_2:=FB^{-2}F^{-1}G,\quad w_3:=[F^{-1},w_2^{-1}],\quad w_4:=w_3w_2w_3^{-1}$$
and get that the words $w_{h}:=G$ and $w_{sh}:=w_2^{15}w_4$ are, respectively, the desired highest and second highest unipotent elements.

\subsection{Arithmeticity for $[266]_\mathrm{R}$} In this case, the generators $M_{-1},M_{-1/2},M_{-1/4},M_{0},M_{1/2}$ and the change of basis matrix $T$ are 
$$M_{-1}=\begin{pmatrix}
	1 & 12 & -16 & 0 \\
	0 & 1 & 0 & 0 \\
	0 & 0 & 1 & 0 \\
	0 & 0 & 0 & 1
\end{pmatrix},\quad
M_{-1/2}=\begin{pmatrix}
	1 & -12/5 & 24/5 & 12/5 \\
	1 & -11/5 & -8/5 & -24/5 \\
	0 & 3/5 & -1/5 & -3/5 \\
	0 & -2/5 & 4/5 & 7/5
\end{pmatrix},\quad
M_{-1/4}=\begin{pmatrix}
	1 & 0 & 0 & 0 \\
	0 & 1 & 0 & 0 \\
	1 & -6 & 1 & -3 \\
	0 & 0 & 0 & 1
\end{pmatrix},$$
$$M_0=\begin{pmatrix}
	1 & 96/5 & -48/5 & 0 \\
	0 & 13/5 & -4/5 & 0 \\
	0 & 36/5 & -13/5 & 0 \\
	1 & 16/5 & -28/5 & -1
\end{pmatrix},\quad
M_{1/2}=\begin{pmatrix}
	5 & -12 & -16 & -12 \\
	0 & 1 & 0 & 0 \\
	1 & -3 & -3 & -3 \\
	0 & 0 & 0 & 1
\end{pmatrix},\quad
T=\begin{pmatrix}
0 & 84 & -120 & 60 \\
0 & 12 & -20 & 0 \\
15 & 9 & -15 & 0 \\
0 & 4 & 0 & 0
\end{pmatrix}.$$
The monodromy group $\Gamma$, with respect to the new basis, is generated by the matrices  $A=T^{-1}M_{-1}T,\ B=T^{-1}M_{-1/2}T,\ C=T^{-1}M_{-1/4}T,\ F=T^{-1}M_{0}T$ and $G=T^{-1}M_{1/2}T$. Now we consider the words
$$w_1:=F^{4}A^{-3},\quad w_2:=[C^{-1},w_1],\quad w_3:=F^{-4}A^3,\quad w_4:=[C,w_3],$$
$$w_5:=w_2w_4, \quad w_6:=B^4G^{-3},\ w_7:=[C,w_6]$$
and get that the words $w_{h}:=C$ and $w_{sh}:=[w_7,w_5]C^{-1324800}$ are, respectively, the desired highest and second highest unipotent elements.

\section*{Appendix}

We list equations defining arrangements of eight planes $O_t\subset\mathbb P^3$ whose associated double octic Calabi-Yau threefolds $\widetilde{X}_t$ satisfy $b_4(\widetilde{X}_t)=4$. The arrangements were classified in \cite{Cy-Ko}, and the labeling is taken from there. Equations are given in homogeneous coordinates $x,y,z,u$ on $\mathbb{P}^3$, and $t$ is a parameter.
\begin{center}
\textbf{Equations of octic arrangements}
\end{center}
\begin{small}
\allowdisplaybreaks\begin{align*}
\textbf{2}.&\quad (y+z)(x+y)(z+u)(tu+x)xyzu\\
\textbf{5}.&\quad (y+z)(x+y)(x+y+z-u)(ty+x+z-u)xyzu\\
\textbf{8}.&\quad (y+z)(x+y)(-z+u)(-ty-tz+tu+x)xyzu\\
\textbf{10}.&\quad (y+z)(x+y)(-z+u)(ty+tz-x+u)xyzu\\
\textbf{16}.&\quad (y+z)(x+y)(tz-y+u)(tx-y+u)xyzu\\
\textbf{20}.&\quad (y+z)(x+y)(x-z+u)(tz-y+u)xyzu\\
\textbf{21}.&\quad (y+z)(x+y)(tz+x-u)(ty+tu-x+u)xyzu\\
\textbf{33}.&\quad (x+y)(y+z)(x-z+u)(x-y-z+tu)xyzu\\
\textbf{35}.&\quad (x-u)(y-u)(z-u)(x-y)(x+ty+(1-t)z-u)xyz\\
\textbf{36}.&\quad (x+y)(y-z+u)(ty-tz-x-y+z-u)(tz+x+y-z+u)xyzu\\
\textbf{53}.&\quad (x+y)(z+u)(tx+ty-tz+u)(ty-x+z+u)xyzu\\
\textbf{70}.&\quad (x + ty)(y-z-u)(x-y-u)(x-y+z)xyzu\\
\textbf{71}.&\quad (x+y)(x+y+z+u)(ty-z-u)(-x+ty-z)xyzu\\
\textbf{73}.&\quad (-y+z+u)(-x-y+z+u)(-ty+tu+x)(tz+tu+x+y)xyzu\\
\textbf{73}.&\quad (-y+z+u)(-x-y+z+u)(-ty+tu+x)(tz+tu+x+y)xyzu\\
\textbf{94}.&\quad (x+y)(-x-y-z+u)(ty-x-z)(-ty+tu+z)xyzu\\
\textbf{95}.&\quad (x+y)(x+y-z+u)(ty-tz-x)(ty+tu-x+z)xyzu\\
\textbf{96}.&\quad (x+y)(x+y-z+u)(tz+y+u)(ty-tz-x-u)xyzu\\
\textbf{97}.&\quad (x+y)(x+y+z+u)(-x+tz-u)(y-u-z)xyzu\\
\textbf{98}.&\quad (x+z-u)(x+z+y)(y+z+u)(y+tz+tu)xyzu\\
\textbf{99}.&\quad (x+y+z)(-x-z+u)(ty+tz-x)(ty-tz+tu+x+y)xyzu\\
\textbf{100}.&\quad (x+y-z+u)(tz+x+y)(ty-tz-u)(tz+y+u)xyzu\\
\textbf{144}.&\quad (x-y+z+u)(ty+x+z)(ty+z+u)(tx-ty+tu-z)xyzu\\
\textbf{152}.&\quad (x+u-y-z)(x+y+z+u)(x-y+tz-tu)(y+u)xyzu\\
\textbf{153}.&\quad (x+z+y)(-x+ty-u)(-x+ty-z-u)(y+z+u)xyzu\\
\textbf{154}.&\quad (x+y+z)(-x-y-z+u)(tz-x+u)(ty-tz+tu+x+y)xyzu\\
\textbf{155}.&\quad (x+y+z)(x+y+z+u )(tx+z+u)(t^{2}y-tx-ty-tu-z) xyzu\\
\textbf{197}.&\quad (x-y-z+u)(x+tz+u)(x+ty+tz)(ty+tz+u)xyzu\\
\textbf{198}.&\quad (x-y-u)(x+y+z)(x-y-z+tx)(y+z+u)xyzu\\
\textbf{199}.&\quad (-x+z+u)(-x+y+u)(tx+y-z)(ty+x-z)xyzu\\
\textbf{200}.&\quad (x+y+z+u)(tz-y-u)(ty+tu-x)(tz+tu-x-y)xyzu\\
\textbf{242}.&\quad (x+y+z)(-x-z+u)(tx+ty+tu+x+y)(ty-tz+tu+x+y)xyzu\\
\textbf{243}.&\quad (x+y+u)(x+y+z)(x+ty+z+u)(y+z+u)xyzu\\
\textbf{244}.&\quad (x+y+z+u)(tz+y+u)(tz+x+u)(tz+tu+x+y) xyzu\\
\textbf{246}.&\quad (x+y+z)(tz-x+u)(ty-tz+tu+x+y)(ty+x+y+z-u) xyzu\\
\textbf{247}.&\quad (x-y-u)(x+y+z)(-x+tz-tu)(y+z+u)xyzu\\
\textbf{248}.&\quad (x+z+u)(x+y+z)(x+(t+1)y-tz+u)(y-z-u)xyzu\\
\textbf{249}.&\quad (x+y+z)(x+z+u)(ty-tz+u)(ty-tz+x+y+u)xyzu\\
\textbf{250}.&\quad (x+y+z)(x+ty-z+u)(x+z+u)(y+z-u)xyzu\\
\textbf{251}.&\quad (x+y+z)(-x-z+u)(ty-tz+tu+x+y)(ty+tz-x+u)xyzu\\
\textbf{252}.&\quad (x+y+u)(x+y+z)(-x+tz+u)(-x-2y+tz-u)xyzu\\
\textbf{253}.&\quad (x+y+z)(-x-z+u)(tz-x-y+u)(ty-tz+tu+x+y)xyzu\\
\textbf{254}.&\quad (x+y+z+u)(ty+tz-x)(tz-y-u)(tz+tu-x-y)xyzu\\
\textbf{255}.&\quad (-x-y+2z+2u)(tz+tu+y-2z)(tz+tu+x+y)(-tx-ty+2tz+2tu+2y-4z)xyzu\\
\textbf{256}.&\quad (x+y+2z)(-tz+tu+y)(-tz+tu+x+y+2z)(-tx-ty-2tz+2tu+2y)xyzu\\
\textbf{257}.&\quad (x+y+2z+2u)(tz+tu+y-2z)(tx+ty+2tz+2tu-2x-4z)(tz+tu+x+y)xyzu\\
\textbf{258}.&\quad (x-y+2z-2u)(x-y+z-u)(x+ty+z+tu)(y-z+2u)xyzu\\
\textbf{259}.&\quad (x+y+z+u)(x-y-z+u)(-tz+tu-x+y)(ty+tu-x-z)xyzu\\
\textbf{262}.&\quad (-x+z+u)(tz+x+y)(ty-tz-z-u)(ty+tu+x+y-z)xyzu\\
\textbf{265}.&\quad (x+y-z+2u)(tx+ty-tz+2z)(ty+2tu-2z)(tu+x+2y-z)xyzu\\
\textbf{266}.&\quad (2x+y+2u)(x+(t+1)y-z+u)(x+ty+z)(y-2z+2u)xyzu\\
\textbf{267}.&\quad (tz+x+y-z)(ty-tz+tu-y)(tx+ty+tu-z)(ty+x-z+u)xyzu\\
\textbf{268}.&\quad (x+y+z)(-2tz+2tu+y)(2tx+2ty+u)(2tx+2ty-x-z+u)xyzu\\
\textbf{273}.&\quad (x+y+z)(2x-2z-u)(x+2ty-z+tu)(2y+2z+u)xyzu\\
\textbf{274}.&\quad (x+y+z)(-x-z+u)(ty-tz+tu+x+y)(-tz+tu+x+y+u)xyzu\\
\textbf{275}.&\quad ((x+y-z)t+y+z)((-8y+4z+u)t-4z-u)((2x+2z+u)t+2z)((-2x-4y+u)t+2x-4y+u)xyzu\\
\textbf{276}.&\quad (x+z+u)(tx-ty-x-z)(tu-y-z-u)(ty+tu+x)xyzu\
\end{align*}
\end{small}

Each arrangement, with standard choice of canonical form, has the associated Picard-Fuchs operator to which we refer by the same number. Let $\mathrm{R}$ be the relation defined in Section \ref{sec:double-octics}, i.e. $\mathrm{R}$ is the smallest symmetric, transitive relation such that $\mathrm{R}(\mathcal{P},\mathcal{Q})$ whenever $\mathcal{Q}$ is a simplification of $\mathcal{P}$. The $\mathrm{R}$-equivalence classes of double octic operators are as follows:
\begin{center}
\textbf{Equivalence classes of orphan operators}
\end{center}
\begin{multline*}
\qquad [33]_\mathrm{R}=\{33,\ 70\},\quad
[35]_\mathrm{R}=\{35,\ 71,\ 247,\ 252\},\quad
[97]_\mathrm{R}=\{97,\ 98\},\quad
[152]_\mathrm{R}=\{152,\ 198\},\\
[153]_\mathrm{R}=\{153,\ 197\},\quad
[243]_\mathrm{R}=\{243\},\quad
[248]_\mathrm{R}=\{248\},\quad
[250]_\mathrm{R}=\{250,\ 258\},\quad
[266]_\mathrm{R}=\{266,\ 273\}
\end{multline*}
\begin{center}
\textbf{Equivalence classes of MUM operators}
\end{center}
\begin{multline*}
[2]_\mathrm{R}=\{2,\ 242,\ 246\},\quad
[5]_\mathrm{R}=\{5\},\quad
[8]_\mathrm{R}=\{8,\ 36,\ 73,\ 249,\ 265\},\quad
[10]_\mathrm{R}=\{10,\ 16\},\quad
[20]_\mathrm{R}=\{20\},\\
[94]_\mathrm{R}=\{94\},\quad
[95]_\mathrm{R}=\{95\},\quad
[96]_\mathrm{R}=\{96,\ 100\},\quad
[99]_\mathrm{R}=\{99,\ 144\},\quad
[154]_\mathrm{R}=\{154,\ 199\},\\
[244]_\mathrm{R}=\{244\},\quad
[251]_\mathrm{R}=\{251\},\quad
[253]_\mathrm{R}=\{253\},\quad
[254]_\mathrm{R}=\{254\},\quad
[255]_\mathrm{R}=\{255,\ 268\},\\
[256]_\mathrm{R}=\{256\},\quad
[257]_\mathrm{R}=\{257,\ 259\},\quad
[262]_\mathrm{R}=\{262\},\\
[267]_\mathrm{R}=\{267,\ 275\},\quad
[274]_\mathrm{R}=\{274\},\quad
[276]_\mathrm{R}=\{276\}\qquad\qquad\qquad\qquad\qquad
\end{multline*}
\noindent The equivalence classes for orphan operators were determined in \cite{Cynk-van Straten}. For MUM operators, they were obtained in private communication with the authors of \cite{Cynk-vanStraten2}.

By Corollary \ref{cor}, to prove Theorem \ref{th:main} it is enough to prove arithmeticity for some symplectic simplification of any representant in each equivalence class. We now give a list of operators whose monodromy matrices were used for the computations in Section \ref{sec:MUM} and \ref{sec:orphan}. We also list Riemann symbols and local monodromy generators. All monodromy groups were determined using Observation \ref{ob:2}. As the generating matrices used in Section \ref{sec:orphan} are exactly the same as in \cite{orphan2}, we only list the generators for the MUM cases.

\begin{center}
\textbf{Double octic operators}
\end{center}

\textbf{Arr. No. 5}
\begin{center}
	\mbox{\(\displaystyle\Theta^{4}\)}
	\mbox{\(\displaystyle-2^{4}t(4 \Theta +1)^{2}(4 \Theta +3)^{2}\)}
\end{center}

\medskip

\[\left\{\begin{tabular}{*{3}c}
0& $\frac{1}{4096}$& $\infty$\\ 
 \hline
0& 0& 1/4\\
0& 1& 1/4\\
0& 1& 3/4\\
0& 2& 3/4\\
\end{tabular}\right\}\]

\medskip

$M_0 =  \left[ \begin {array}{cccc} 1&0&0&0\\ \noalign{\medskip}1&1&0&0\\ \noalign{\medskip}0&4&1&0\\ \noalign{\medskip}0&0&1&1\end {array} \right] $
$M_{\frac{1}{4096}} =  \left[ \begin {array}{cccc} 1&-4&-1&-1\\ \noalign{\medskip}0&1&0&0\\ \noalign{\medskip}0&0&1&0\\ \noalign{\medskip}0&0&0&1\end {array} \right] $

\medskip

\textbf{Arr. No. 20}
\begin{center}
	\mbox{\(\displaystyle\Theta^{4}\)}
	\mbox{\(\displaystyle+2^{4}t(192 \Theta^{3}+144 \Theta^{2}+48 \Theta +7)\)}
	\mbox{\(\displaystyle-2^{13}t^{2}(56 \Theta^{4}+32 \Theta^{3}-274 \Theta^{2}-180 \Theta -41)\)}
	\mbox{\(\displaystyle+2^{22}t^{3}(8 \Theta^{4}+192 \Theta^{3}+118 \Theta^{2}+12 \Theta -7)\)}
	\mbox{\(\displaystyle+2^{31}t^{4}(2 \Theta +1)(12 \Theta^{3}-6 \Theta^{2}-26 \Theta -13)\)}
	\mbox{\(\displaystyle-2^{41}t^{5}(\Theta +1)^{2}(2 \Theta +1)(2 \Theta +3)\)}
\end{center}

\medskip

\[\left\{\begin{array}{*{5}c}
	{\frac{1}{512}}& 0& {\frac{1}{512}}& {\frac{1}{256}}& \infty\\
	\hline
	0& 0& 0& 0& 1/2\\
	1& 0& 1& 1/2& 1\\
	3& 0& 1& 1/2& 1\\
	4& 0& 2& 1& 3/2\\
\end{array}\right\}\]

\medskip

$M_0 =  \left[ \begin {array}{cccc} 1&0&0&0\\ \noalign{\medskip}1&1&0&0\\ \noalign{\medskip}0&16&1&0\\ \noalign{\medskip}0&0&1&1\end {array} \right] $
$M_{\frac{1}{512}} =   \left[ \begin {array}{cccc} 1&-4&-1&-1\\ \noalign{\medskip}0&1&0&0
\\ \noalign{\medskip}0&0&1&0\\ \noalign{\medskip}0&0&0&1\end {array}
\right]$
$M_{\frac{1}{256}} =  \left[ \begin {array}{cccc} -9&-4&1/2&3\\
\noalign{\medskip}-3&-1&-1/4&1/2\\
\noalign{\medskip}32&16&1&-8\\
\noalign{\medskip}-32&-16&0&9\end {array}
\right] $

\medskip

\textbf{Arr. No. 33}
\begin{center}
\(\displaystyle {\Theta}^{2} \left( \Theta-1 \right) ^{2}
-\frac1{8}\,t{\Theta}^{2} \left( 20\,{\Theta}^{2}+3 \right) 
+\frac1{16}\,{t}^{2} \left( 8\,{\Theta}^{2}+8\,\Theta+3 \right)  \left( 2\,\Theta+1 \right) ^{2}
-\frac{1}{32}\,{t}^{3} \left( 2\,\Theta+3 \right) ^{2} \left( 2\,\Theta+1\right) ^{2}
\)

\medskip

\(\displaystyle
\left\{ \begin {array}{cccc}   0 & 1&   2& \infty \\\hline
0&0&0&1/2\\
0&1/2&1&1/2\\
1&1/2&1&3/2\\
1&1&2&3/2
\end {array} \right\} \)
\end{center}

\medskip

\textbf{Arr. No. 94}
\begin{center}
	\mbox{\(\displaystyle\Theta^{4}\)}
	\mbox{\(\displaystyle-2^{4}t(176 \Theta^{4}-32 \Theta^{3}+4 \Theta^{2}+20 \Theta +5)\)}
	\mbox{\(\displaystyle+2^{12}t^{2}(640 \Theta^{4}+256 \Theta^{3}+680 \Theta^{2}+224 \Theta +27)\)}
	\mbox{\(\displaystyle-2^{22}t^{3}(220 \Theta^{4}+648 \Theta^{3}+596 \Theta^{2}+348 \Theta +85)\)}
	\mbox{\(\displaystyle+2^{30}t^{4}(116 \Theta^{4}+1024 \Theta^{3}+1608 \Theta^{2}+1072 \Theta +281)\)}
	\mbox{\(\displaystyle+2^{38}t^{5}(32 \Theta^{4}-448 \Theta^{3}-1588 \Theta^{2}-1404 \Theta -437)\)}
	\mbox{\(\displaystyle-2^{46}t^{6}(80 \Theta^{4}+288 \Theta^{3}-88 \Theta^{2}-384 \Theta -179)\)}
	\mbox{\(\displaystyle+2^{57}t^{7}(2 \Theta^{4}+28 \Theta^{3}+56 \Theta^{2}+42 \Theta +11)\)}
	\mbox{\(\displaystyle+2^{66}t^{8}(\Theta +1)^{4}\)}
\end{center}

\medskip

\[\left\{\begin{tabular}{*{7}c}
	0& {$\frac{1}{256}$}& $\alpha_{1}$& $\alpha_{2}$& $\beta_{1}$& $\beta_{2}$& $\infty$\\
	\hline
	0& 0& 0& 0& 0& 0& 1\\
	0& 1/2& 1& 1& 1& 1& 1\\
	0& 1/2& 1& 1& 3& 3& 1\\
	0& 1& 2& 2& 4& 4& 1\\
\end{tabular}\right\}\]

$\alpha_{i}$ are roots of $t^{2}-\frac{1}{256} t +\frac{1}{65536}$

$\beta_{i}$ are roots of $t^{2}+\frac{1}{128} t -\frac{1}{131072}$

\medskip

$M_0 = \left[ \begin {array}{cccc} 1&0&0&0\\ \noalign{\medskip}1&1&0&0
\\ \noalign{\medskip}0&16&1&0\\ \noalign{\medskip}0&0&1&1\end {array}
\right]$
$M_{\alpha_1} = \left[ \begin {array}{cccc} 1&0&-1&-1\\ \noalign{\medskip}0&1&0&0
\\ \noalign{\medskip}0&0&1&0\\ \noalign{\medskip}0&0&0&1\end {array}
\right]$
$M_{\alpha_2} = \left[ \begin {array}{cccc} 5&0&-1&-1\\ \noalign{\medskip}0&1&0&0
\\ \noalign{\medskip}0&0&1&0\\ \noalign{\medskip}16&0&-4&-3
\end {array} \right]$

$M_{\frac{1}{256}} =\left[ \begin {array}{cccc} -3&-8&-1&0\\ \noalign{\medskip}-3&-7&-9/4
&-1\\ \noalign{\medskip}32&80&21&8\\ \noalign{\medskip}-52&-128&-31&-
11\end {array} \right]$

\medskip

\textbf{Arr. No. 95}
\begin{center}
	\mbox{\(\displaystyle\Theta^{4}\)}
	\mbox{\(\displaystyle+2^{4}t(144 \Theta^{4}-192 \Theta^{3}-132 \Theta^{2}-36 \Theta -5)\)}
	\mbox{\(\displaystyle+2^{13}t^{2}(112 \Theta^{4}-512 \Theta^{3}+98 \Theta^{2}+50 \Theta +13)\)}
	\mbox{\(\displaystyle-2^{20}t^{3}(544 \Theta^{4}+384 \Theta^{3}+332 \Theta^{2}+108 \Theta +21)\)}
	\mbox{\(\displaystyle-2^{30}5t^{4}(12 \Theta^{4}-23 \Theta^{2}-23 \Theta -7)\)}
	\mbox{\(\displaystyle+2^{40}5^{2}t^{5}(\Theta +1)^{4}\)}
\end{center}

 \medskip
 
\[\left\{\begin{tabular}{*{5}c}
-1/256& -1/1280& 0& 1/256& $\infty$\\ 
 \hline
0& 0& 0& 0& 1\\
1& 1& 0& 1/2& 1\\
1& 3& 0& 1/2& 1\\
2& 4& 0& 1& 1\\
\end{tabular}\right\}\]

\medskip

$M_0 = \left[ \begin {array}{cccc} 1&0&0&0\\ \noalign{\medskip}1&1&0&0\\ \noalign{\medskip}0&96&1&0\\ \noalign{\medskip}0&0&1&1\end {array} \right]
M_{\frac{1}{256}}=\left[ \begin {array}{cccc} -1&-8&1/3&1/2\\ \noalign{\medskip}0&1&-1/
6&-1/6\\ \noalign{\medskip}0&0&9&8\\ \noalign{\medskip}0&0&-10&-9
\end {array} \right]$
$M_{-1/256} = \left[ \begin {array}{cccc} 1&0&0&0\\ \noalign{\medskip}2&5&1/24&0
\\ \noalign{\medskip}-192&-384&-3&0\\ \noalign{\medskip}288&576&6&1
\end {array} \right]
$

\medskip

\textbf{Arr. No. 97}
\begin{center}
\(\Theta\, \left( \Theta-1 \right)  \left( \Theta -\frac 12\right) ^{2}
+\frac18\,t{\Theta}^{2} \left( 20\,{\Theta}^{2}+7 \right) \
+\frac1{32}\,{t}^{2} \left( 16\,{\Theta}^{2}+16\,\Theta+7 \right)  \left( 2\,\Theta+1 \right) ^{2}
+\frac1{32}\,{t}^{3} \left( 2\,\Theta+3 \right) ^{2} \left( 2\,\Theta+1 \right) ^{2}
\)

\medskip

\(\left\{
\begin {array}{cccc}0&-1&-2&\infty  \\
\hline
0&0&0&1/2\\
1/2&0&1&1/2\\
1/2&1&1&3/2\\
1&1&2&3/2
\end {array} \right\} \)

\end{center}

\medskip

\textbf{Arr. No.  99}
\begin{center}
	\mbox{\(\displaystyle\Theta^{4}\)}
	\mbox{\(\displaystyle-2^{4}t(3072 \Theta^{4}+5120 \Theta^{3}+3904 \Theta^{2}+1344 \Theta +169)\)}
	\mbox{\(\displaystyle+2^{23}t^{2}(4 \Theta +3)(24 \Theta^{3}+62 \Theta^{2}+49 \Theta +9)\)}
	\mbox{\(\displaystyle-2^{34}t^{3}(4 \Theta +1)(4 \Theta +3)(4 \Theta +7)(4 \Theta +9)\)}
\end{center}

\medskip

\[\left\{\begin{tabular}{*{3}c}
	0& 1/16384& $\infty$\\ 
	\hline
	0& 0& 1/4\\
	0& 1/4& 3/4\\
	0& 1/4& 7/4\\
	0& 1/2& 9/4\\
\end{tabular}\right\}\]

$M_{0}=\left[ \begin {array}{cccc} 1&0&0&0\\ \noalign{\medskip}1&1&0&0\\ \noalign{\medskip}0&8&1&0\\ \noalign{\medskip}0&0&1&1\end {array} \right] $\qquad
$M_{\frac{1}{16348}}=\left[ \begin {array}{cccc} i&0&i/4&0\\ \noalign{\medskip}0&-i&0&i/4\\ \noalign{\medskip}0&8\,i&-i&-2\,i\\ \noalign{\medskip}0&-8\,i&2\,i&3\,i\end {array} \right]$

\begin{remark}
As explained in Example \ref{ex:99}, monodromy group of this operator is not symplectic. Matrices in \ref{ssec:99} correspond to $M_0$ and $M_{\frac{1}{16348}}^2$.
\end{remark}

\medskip

\textbf{Arr. No 152}

\begin{center}
	
	\(
	\Theta\, \left( \Theta-1 \right)  \left( \Theta -\frac 12 \right) ^{2}
	+\frac12\,t\Theta\, \left( 2\,{\Theta}^{3}-8\,{\Theta}^{2}+6\,\Theta-1 \right) 
	+{t}^{2} \left( -2\,{\Theta}^{4}-4\,{\Theta}^{3}-\frac{11}4\,{\Theta}^{2}-{\frac {17}{4}}\,\Theta-{\frac {11}{16}} \right)
	+{t}^{3} \left( -2\,{\Theta}^{4}+\frac14\,{\Theta}^{2}+\frac72\,\Theta+{\frac {9}{8}} \right) 
	+\frac1{16}\,{t}^{4} \left( 2\,\Theta+1 \right)  \left( 8\,{\Theta}^{3}+44\,{\Theta}^{2}+62\,\Theta+25 \right) 
	+\frac14\,{t}^{5} \left( 2\,\Theta+3 \right)  \left( 2\,\Theta+1 \right)  \left( \Theta+1 \right) ^{2}
	\)

\medskip

\(\left\{
	\begin {array}{cccc}
	1&0&-1&\infty\\\hline
	0&0&0&1/2\\
	1/2&1/2&0&1\\
	1/2&1/2&2&1\\
	1&1&2&3/2
	\end {array} \right\} \)
	
\end{center}

\medskip

\textbf{Arr. No 153}

\begin{center}
	
	\(\Theta\, \left( \Theta-1 \right)  \left(\Theta -\frac12\right) ^{2}
	+\frac18\,t\Theta\, \left( 28\,{\Theta}^{3}-16\,{\Theta}^{2}+17\,\Theta-2 \right) 
	+{t}^{2} \left( {\frac {19}{4}}\,{\Theta}^{4}+\frac72\,{\Theta}^{3}+{\frac {39}{8}}\,{\Theta}^{2}+{\frac {13}{8}}\,\Theta+{\frac {19}{64}} \right) 
	+{t}^{3} \left( {\frac {25}{8}}\,{\Theta}^{4}+6\,{\Theta}^{3}+{\frac {109}{16}}\,{\Theta}^{2}+\frac72\,\Theta+{\frac {89}{128}} \right) 
	+{\frac {1}{64}}\,{t}^{4} \left( 2\,\Theta+1 \right)  \left( 32\,{\Theta}^{3}+80\,{\Theta}^{2}+82\,\Theta+29 \right) 
	+\frac1{32}\,{t}^{5} \left( 2\,\Theta+3 \right)  \left( 2\,\Theta+1 \right)  \left( \Theta+1 \right) ^{2}
	\)
	
\medskip
	
\(\left\{
	\begin {array}{cccc}0&-1&-2&\infty  \\\hline
	0&0&0&1/2\\
	1/2&1/2&1/2&1\\
	1/2&1/2&3/2&1\\
	1&1&2&3/2
	\end {array} \right\} \)
	
\end{center}

\medskip

\textbf{Arr. No. 154}
\begin{center}
	\mbox{\(\displaystyle\Theta^{4}\)}
	\mbox{\(\displaystyle-2^{4}t(56 \Theta^{4}+16 \Theta^{3}+22 \Theta^{2}+14 \Theta +3)\)}
	\mbox{\(\displaystyle+2^{10}t^{2}(308 \Theta^{4}+272 \Theta^{3}+347 \Theta^{2}+174 \Theta +35)\)}
	\mbox{\(\displaystyle-2^{18}t^{3}(212 \Theta^{4}+384 \Theta^{3}+473 \Theta^{2}+282 \Theta +69)\)}
	\mbox{\(\displaystyle+2^{26}t^{4}(77 \Theta^{4}+232 \Theta^{3}+327 \Theta^{2}+226 \Theta +62)\)}
	\mbox{\(\displaystyle-2^{35}t^{5}(\Theta +1)^{2}(7 \Theta^{2}+17 \Theta +13)\)}
	\mbox{\(\displaystyle+2^{42}t^{6}(\Theta +1)^{2}(\Theta +2)^{2}\)}
\end{center}

\medskip

\[\left\{\begin{array}{*{5}c}
	0& {\frac{1}{256}}& {\frac{1}{128}}& {\frac{1}{64}}& \infty\\
	\hline
	0& 0& 0& 0& 1\\
	0& 1& 1/2& 1/2& 1\\
	0& 3& 1/2& 1/2& 2\\
	0& 4& 1& 1& 2\\
\end{array}\right\}\]

\medskip

$M_0 =  \left[ \begin {array}{cccc} 1&0&0&0\\ \noalign{\medskip}1&1&0&0
\\ \noalign{\medskip}0&384&1&0\\ \noalign{\medskip}0&0&1&1\end {array}
\right]$
$M_{\frac{1}{64}} = 
\left[ \begin {array}{cccc} -1&-16&3/8&1/2\\ \noalign{\medskip}0&1&-1
/8&-1/8\\ \noalign{\medskip}0&0&17&16\\ \noalign{\medskip}0&0&-18&-17
\end {array} \right]$
$M_{\frac{1}{128}} = \left[ \begin {array}{cccc} -1&-8&-1/24&0\\ \noalign{\medskip}0&-3&-1
/16&-1/24\\ \noalign{\medskip}0&768&13&8\\ \noalign{\medskip}-48&-1152
&-16&-9\end {array} \right]$

\medskip

\textbf{Arr. No. 244}
\begin{center}
	\mbox{\(\displaystyle\Theta^{4}\)}
	\mbox{\(\displaystyle-2^{4}t(44 \Theta^{4}+88 \Theta^{3}+66 \Theta^{2}+22 \Theta +3)\)}
	\mbox{\(\displaystyle+2^{10}t^{2}(\Theta +1)^{2}(76 \Theta^{2}+152 \Theta +63)\)}
	\mbox{\(\displaystyle-2^{16}3^{2}t^{3}(\Theta +1)(\Theta +2)(2 \Theta +1)(2 \Theta +5)\)}
\end{center}

\medskip

\[\left\{\begin{tabular}{*{4}c}
	0& 1/576& 1/64& $\infty$\\ 
	\hline
	0& 0& 0& 1/2\\
	0& 1& 0& 1\\
	0& 1& 1& 2\\
	0& 2& 1& 5/2\\
\end{tabular}\right\}\]

\medskip

$M_0 =  \left[ \begin {array}{cccc} 1&0&0&0\\ \noalign{\medskip}1&1&0&0\\ \noalign{\medskip}0&8&1&0\\ \noalign{\medskip}0&0&1&1\end {array} \right] $
$M_{\frac{1}{576}} =  \left[ \begin {array}{cccc} 1&-4&-1&-1\\ \noalign{\medskip}0&1&0&0\\ \noalign{\medskip}0&0&1&0\\ \noalign{\medskip}0&0&0&1\end {array} \right] $
$M_{\tfrac{1}{64}} =  \left[ \begin {array}{cccc} 3&12&4&3\\ \noalign{\medskip}-2&-7&-2&-1\\ \noalign{\medskip}8&24&5&0\\ \noalign{\medskip}-4&-8&0&3\end {array} \right] $

\medskip

\textbf{Arr. No. 248}
\begin{center}
\(\Theta\, \left( \Theta-2 \right)  \left( \Theta-1 \right) ^{2}
+\frac16\,t\Theta\, \left( \Theta-1 \right)  \left( 37\,{\Theta}^{2}-61\,\Theta+36 \right)
+\frac16\,{t}^{2}\Theta\, \left( 91\,{\Theta}^{3}-124\,{\Theta}^{2}+121\,\Theta-36 \right)
+{t}^{3} \left( {\frac {115}{6}}\,{\Theta}^{4}-\frac53\,{\Theta}^{3}+{\frac {107}{6}}\,{\Theta}^{2}+\frac23\,\Theta+\frac12 \right) 
+{t}^{4} \left( {\frac {79}{6}}\,{\Theta}^{4}+16\,{\Theta}^{3}+{\frac
{113}{6}}\,{\Theta}^{2}+8\,\Theta+\frac32 \right)
+\frac16\,{t}^{5} \left( 2\,\Theta+1 \right)  \left(
14\,{\Theta}^{3}+29\,{\Theta}^{2}+27\,\Theta+9 \right) 
+\frac16\,{t}^{6} \left( 2\,\Theta+3 \right)  \left( 2\,\Theta+1
\right)  \left( \Theta+1 \right) ^{2} 
\)

\medskip

\(\left\{
\begin {array}{cccccc} 0&-1/2&-1&-3/2&-2&\infty\\\hline
0&0&0&0&0&1/2\\
1&1&0&1&1&1\\
1&1&2&1&1&1\\
2&2&2&2&2&3/2
\end {array} \right\} \)
\end{center}

\medskip

\textbf{Arr. No. 251}
\\\begin{center}
	\mbox{\(\displaystyle\Theta^{4}\)}
	\mbox{\(\displaystyle+2^{4}3t(112 \Theta^{4}+32 \Theta^{3}+40 \Theta^{2}+24 \Theta +5)\)}
	\mbox{\(\displaystyle+2^{13}t^{2}(1408 \Theta^{4}+1312 \Theta^{3}+1596 \Theta^{2}+784 \Theta +165)\)}
	\mbox{\(\displaystyle+2^{22}3t^{3}(988 \Theta^{4}+2088 \Theta^{3}+2591 \Theta^{2}+1485 \Theta +372)\)}
	\mbox{\(\displaystyle+2^{28}t^{4}(24464 \Theta^{4}+111040 \Theta^{3}+165136 \Theta^{2}+111992 \Theta +31983)\)}
	\mbox{\(\displaystyle+2^{38}3^{2}t^{5}(288 \Theta^{4}+6544 \Theta^{3}+13980 \Theta^{2}+11216 \Theta +3605)\)}
	\mbox{\(\displaystyle-2^{46}t^{6}(14528 \Theta^{4}-36480 \Theta^{3}-205340 \Theta^{2}-205716 \Theta -76023)\)}
	\mbox{\(\displaystyle-2^{55}3t^{7}(4848 \Theta^{4}+13680 \Theta^{3}-20224 \Theta^{2}-34444 \Theta -16035)\)}
	\mbox{\(\displaystyle-2^{64}3^{2}t^{8}(384 \Theta^{4}+4704 \Theta^{3}+2868 \Theta^{2}-852 \Theta -1307)\)}
	\mbox{\(\displaystyle+2^{74}3t^{9}(388 \Theta^{4}-1800 \Theta^{3}-3283 \Theta^{2}-2097 \Theta -333)\)}
	\mbox{\(\displaystyle+2^{80}3^{2}t^{10}(784 \Theta^{4}+1184 \Theta^{3}+240 \Theta^{2}-592 \Theta -297)\)}
	\mbox{\(\displaystyle+2^{93}3^{3}t^{11}(\Theta +1)^{2}(4 \Theta^{2}+8 \Theta +5)\)}
	\mbox{\(\displaystyle+2^{100}3^{2}t^{12}(\Theta +1)(\Theta +2)(2 \Theta +3)^{2}\)}
\end{center}

\medskip

\[\left\{\begin{tabular}{*{9}c}
	-{$\frac{1}{256}$}& -{$\frac{1}{512}$}& 0& $\alpha_{1}$& $\alpha_{2}$& $\beta_{1}$& $\beta_{2}$& $\beta_{3}$& $\infty$\\
	\hline
	0& 0& 0& 0& 0& 0& 0& 0& 1\\
	1/2& 1/2& 0& 1& 1& 1& 1& 1& 3/2\\
	1/2& 1/2& 0& 1& 1& 3& 3& 3& 3/2\\
	1& 1& 0& 2& 2& 4& 4& 4& 2\\
\end{tabular}\right\}\]

$\alpha_{i}$ are roots of $t^{2}+\frac{3}{256} t +\frac{1}{65536}$

$\beta_{i}$ are roots of $t^{3}-\frac{1}{131072} t -\frac{1}{201326592}$

\medskip

$M_0 =  \left[ \begin {array}{cccc} 1&0&0&0\\ \noalign{\medskip}1&1&0&0\\ \noalign{\medskip}0&32&1&0\\ \noalign{\medskip}0&0&1&1\end {array} \right] $
$M_{-\frac{1}{512}} = \left[ \begin {array}{cccc} -1&-24&0&1/2
\\ \noalign{\medskip}0&9&-1/2&-1/2
\\ \noalign{\medskip}0&-256&17&16\\ \noalign{\medskip}0&416&-26&-25
\end {array} \right]$
$M_{\frac{1}{256}} = \left[ \begin {array}{cccc} -5&-48&4&7/2\\ \noalign{\medskip}3&25&-31/8&-3\\ \noalign{\medskip}-96&-768&137&104\\ 
\noalign{\medskip}144&1152&-207&-157\end {array} \right]$

$M_{\alpha_1} =  \left[ \begin {array}{cccc} 1&0&0&0\\ \noalign{\medskip}1&5&1/8&0\\ \noalign{\medskip}-32&-128&-3&0\\ \noalign{\medskip}56&224&7&1\end {array} \right] $
$M_{\alpha_2} =  \left[ \begin {array}{cccc} -11&-64&-9/2&-2\\ \noalign{\medskip}15&81&45/8&5/2\\ \noalign{\medskip}-576&-3072&-215&-96\\ \noalign{\medskip}888&4736&333&149\end {array} \right] $

\medskip

\textbf{Arr. No. 253}
\begin{center}
	\mbox{\(\displaystyle\Theta^{4}\)}
	\mbox{\(\displaystyle+2^{4}t(288 \Theta^{4}-96 \Theta^{3}-24 \Theta^{2}+24 \Theta +7)\)}
	\mbox{\(\displaystyle+2^{13}t^{2}(864 \Theta^{4}-240 \Theta^{3}+438 \Theta^{2}+96 \Theta -7)\)}
	\mbox{\(\displaystyle+2^{20}t^{3}(3856 \Theta^{4}+1152 \Theta^{3}+1036 \Theta^{2}+192 \Theta -53)\)}
	\mbox{\(\displaystyle+2^{30}t^{4}(636 \Theta^{4}-1440 \Theta^{3}-2303 \Theta^{2}-1988 \Theta -672)\)}
	\mbox{\(\displaystyle-2^{38}t^{5}(320 \Theta^{4}+7928 \Theta^{3}+14109 \Theta^{2}+11270 \Theta +3517)\)}
	\mbox{\(\displaystyle-2^{48}t^{6}(134 \Theta^{4}+1830 \Theta^{3}+3688 \Theta^{2}+3585 \Theta +1195)\)}
	\mbox{\(\displaystyle-2^{56}t^{7}(187 \Theta^{4}+356 \Theta^{3}-2355 \Theta^{2}-2866 \Theta -1199)\)}
	\mbox{\(\displaystyle-2^{65}t^{8}(91 \Theta^{4}+202 \Theta^{3}-1069 \Theta^{2}-2020 \Theta -948)\)}
	\mbox{\(\displaystyle-2^{74}t^{9}(2 \Theta^{4}-120 \Theta^{3}-211 \Theta^{2}-198 \Theta -69)\)}
	\mbox{\(\displaystyle+2^{84}t^{10}(\Theta^{4}+44 \Theta^{3}+122 \Theta^{2}+121 \Theta +41)\)}
	\mbox{\(\displaystyle+2^{92}t^{11}(\Theta +1)^{2}(\Theta^{2}+2 \Theta +2)\)}
	\mbox{\(\displaystyle+2^{101}t^{12}(\Theta +1)^{2}(\Theta +2)^{2}\)}
\end{center}

\medskip

\[\left\{\begin{tabular}{*{10}c}
	-{$\frac{1}{256}$}& -{$\frac{1}{512}$}& 0& {$\frac{1}{256}$}& $\alpha_{1}$& $\alpha_{2}$& $\beta_{1}$& $\beta_{2}$& $\beta_{3}$& $\infty$\\
	\hline
	0& 0& 0& 0& 0& 0& 0& 0& 0& 1\\
	1/2& 1& 0& 1& 1& 1& 1& 1& 1& 1\\
	1/2& 1& 0& 1& 1& 1& 3& 3& 3& 2\\
	1& 2& 0& 2& 2& 2& 4& 4& 4& 2\\
\end{tabular}\right\}\]

$\alpha_{i}$ are roots of $t^{2}-\frac{1}{256} t -\frac{1}{65536}$

$\beta_{i}$ are roots of $t^{3}+\frac{7}{262144} t +\frac{1}{67108864}$

\medskip

$M_0 =  \left[ \begin {array}{cccc} 1&0&0&0\\ \noalign{\medskip}1&1&0&0\\ \noalign{\medskip}0&16&1&0\\ \noalign{\medskip}0&0&1&1\end {array} \right] $
$M_{\frac{1}{256}} =  \left[ \begin {array}{cccc} 1&0&-1&-1\\ \noalign{\medskip}0&1&0&0\\ \noalign{\medskip}0&0&1&0\\ \noalign{\medskip}0&0&0&1\end {array} \right] $
$M_{-\frac{1}{512}} =  \left[ \begin {array}{cccc} 1&0&0&0\\ \noalign{\medskip}4&9&1/2&0\\ \noalign{\medskip}-64&-128&-7&0\\ \noalign{\medskip}96&192&12&1\end {array} \right] $

$M_{-\frac{1}{256}} = \left[ \begin {array}{cccc} -7&-24&1/2&5\\ \noalign{\medskip}-4&-3&-3/4&1/2\\ \noalign{\medskip}32&80&1&-16\\ \noalign{\medskip}-32&-48&-4&9\end {array} \right]$
$M_{\alpha_1} =  \left[ \begin {array}{cccc} 7&4&1/2&-1\\ \noalign{\medskip}9&7&3/4&-3/2\\ \noalign{\medskip}-24&-16&-1&4\\ \noalign{\medskip}60&40&5&-9\end {array} \right] $
$M_{\alpha_2} =  \left[ \begin {array}{cccc} 3&4&-1/2&-1\\ \noalign{\medskip}1&3&-1/4&-1/2\\ \noalign{\medskip}-8&-16&3&4\\ \noalign{\medskip}12&24&-3&-5\end {array} \right] $

\medskip

\textbf{Arr. No. 254}
\begin{center}
	\mbox{\(\displaystyle\Theta^{4}\)}
	\mbox{\(\displaystyle-2^{2}t(36 \Theta^{4}+42 \Theta^{3}+41 \Theta^{2}+20 \Theta +4)\)}
	\mbox{\(\displaystyle+2^{4}t^{2}(545 \Theta^{4}+1226 \Theta^{3}+1595 \Theta^{2}+1068 \Theta +300)\)}
	\mbox{\(\displaystyle-2^{7}t^{3}(2299 \Theta^{4}+7530 \Theta^{3}+12099 \Theta^{2}+9720 \Theta +3188)\)}
	\mbox{\(\displaystyle+2^{10}t^{4}(6031 \Theta^{4}+25394 \Theta^{3}+47973 \Theta^{2}+44006 \Theta +16044)\)}
	\mbox{\(\displaystyle-2^{13}t^{5}(10465 \Theta^{4}+51802 \Theta^{3}+109897 \Theta^{2}+111294 \Theta +43840)\)}
	\mbox{\(\displaystyle+2^{16}t^{6}(12696 \Theta^{4}+67620 \Theta^{3}+151112 \Theta^{2}+161706 \Theta +66645)\)}
	\mbox{\(\displaystyle-2^{19}t^{7}(11536 \Theta^{4}+60824 \Theta^{3}+129846 \Theta^{2}+134162 \Theta +53829)\)}
	\mbox{\(\displaystyle+2^{22}t^{8}(8312 \Theta^{4}+42320 \Theta^{3}+80932 \Theta^{2}+69724 \Theta +22325)\)}
	\mbox{\(\displaystyle-2^{25}t^{9}(4688 \Theta^{4}+23712 \Theta^{3}+45584 \Theta^{2}+36336 \Theta +9559)\)}
	\mbox{\(\displaystyle+2^{29}t^{10}(992 \Theta^{4}+4768 \Theta^{3}+9728 \Theta^{2}+9024 \Theta +3117)\)}
	\mbox{\(\displaystyle-2^{33}t^{11}(160 \Theta^{4}+736 \Theta^{3}+1352 \Theta^{2}+1160 \Theta +389)\)}
	\mbox{\(\displaystyle+2^{37}t^{12}(2 \Theta +3)^{4}\)}
\end{center}

\medskip

\[\left\{\begin{tabular}{*{9}c}
	0& {$\frac{1}{16}$}& {$\frac{1}{8}$}& $\alpha_{1}$& $\alpha_{2}$& $\beta_{1}$& $\beta_{2}$& $\beta_{3}$& $\infty$\\
	\hline
	0& 0& 0& 0& 0& 0& 0& 0& 3/2\\
	0& 0& 1& 1& 1& 1& 1& 1& 3/2\\
	0& 0& 1& 1& 1& 3& 3& 3& 3/2\\
	0& 0& 2& 2& 2& 4& 4& 4& 3/2\\
\end{tabular}\right\}\]

$\alpha_{i}$ are roots of $t^{2}-\frac{3}{16} t +\frac{1}{256}$

$\beta_{i}$ are roots of $t^{3}-\frac{1}{16} t^{2}+\frac{5}{128} t -\frac{1}{512}$

\medskip

$M_0 = \left[ \begin {array}{cccc} 1&0&0&0\\ \noalign{\medskip}1&1&0&0
\\ \noalign{\medskip}0&64&1&0\\ \noalign{\medskip}0&0&1&1\end {array}
\right]$
$M_{\frac{1}{16}} = \left[ \begin {array}{cccc} 1&32&3&3\\ \noalign{\medskip}-2&13&3/2&2\\ \noalign{\medskip}48&-464&-51&-64\\ \noalign{\medskip}-24&
320&34&41\end {array} \right]$

$M_{\frac{1}{8}} = \left[ \begin {array}{cccc} 25&-32&-4&-8\\ \noalign{\medskip}12&-15&-
2&-4\\ \noalign{\medskip}-288&384&49&96\\ \noalign{\medskip}168&-224&-
28&-55\end {array} \right]$
$M_{\alpha_1} = \left[ \begin {array}{cccc} 1&-16&-1&-1\\ \noalign{\medskip}0&1&0&0
\\ \noalign{\medskip}0&0&1&0\\ \noalign{\medskip}0&0&0&1\end {array}
\right]$
$M_{\alpha_2} = \left[ \begin {array}{cccc} 9&0&0&-1\\ \noalign{\medskip}8&1&0&-1
\\ \noalign{\medskip}-128&0&1&16\\ \noalign{\medskip}64&0&0&-7
\end {array} \right]$

\medskip

\textbf{Arr. No. 255}
\begin{center}
	\mbox{\(\displaystyle\Theta^{4}\)}
	\mbox{\(\displaystyle+\frac{2^{2}}{5}t(4 \Theta^{4}+56 \Theta^{3}+53 \Theta^{2}+25 \Theta +5)\)}
	\mbox{\(\displaystyle-\frac{2^{4}}{5^{2}}t^{2}(976 \Theta^{4}+6208 \Theta^{3}+9016 \Theta^{2}+6360 \Theta +1985)\)}
	\mbox{\(\displaystyle+\frac{2^{8}}{5^{2}}t^{3}(832 \Theta^{4}-2304 \Theta^{3}-11276 \Theta^{2}-12780 \Theta -5495)\)}
	\mbox{\(\displaystyle+\frac{2^{13}}{5^{2}}t^{4}(176 \Theta^{4}+4672 \Theta^{3}+16244 \Theta^{2}+19860 \Theta +9145)\)}
	\mbox{\(\displaystyle-\frac{2^{16}}{5^{2}}t^{5}(1824 \Theta^{4}+8448 \Theta^{3}+1052 \Theta^{2}-6884 \Theta -5771)\)}
	\mbox{\(\displaystyle+\frac{2^{21}}{5^{2}}t^{6}(432 \Theta^{4}+192 \Theta^{3}-3816 \Theta^{2}-9540 \Theta -5869)\)}
	\mbox{\(\displaystyle+\frac{2^{24}}{5^{2}}t^{7}(704 \Theta^{4}+10048 \Theta^{3}+21804 \Theta^{2}+22348 \Theta +7847)\)}
	\mbox{\(\displaystyle-\frac{2^{29}}{5^{2}}t^{8}(472 \Theta^{4}+2176 \Theta^{3}+7884 \Theta^{2}+11644 \Theta +5965)\)}
	\mbox{\(\displaystyle+\frac{2^{32}}{5^{2}}t^{9}(336 \Theta^{4}+672 \Theta^{3}+1144 \Theta^{2}+2904 \Theta +2145)\)}
	\mbox{\(\displaystyle+\frac{2^{36}}{5^{2}}t^{10}(368 \Theta^{4}+1216 \Theta^{3}+1304 \Theta^{2}-240 \Theta -697)\)}
	\mbox{\(\displaystyle-\frac{2^{44}}{5^{2}}t^{11}(2 \Theta +3)(4 \Theta^{3}+28 \Theta^{2}+51 \Theta +28)\)}
	\mbox{\(\displaystyle-\frac{2^{46}}{5^{2}}t^{12}(2 \Theta +3)^{4}\)}
\end{center}

\medskip

\[\left\{\begin{tabular}{*{9}c}
	-{$\frac{1}{16}$}& 0& {$\frac{1}{16}$}& $\alpha_{1}$& $\alpha_{2}$& $\beta_{1}$& $\beta_{2}$& $\beta_{3}$& $\infty$\\
	\hline
	0& 0& 0& 0& 0& 0& 0& 0& 3/2\\
	0& 0& 1/2& 1& 1& 1& 1& 1& 3/2\\
	1& 0& 1/2& 1& 1& 3& 3& 3& 3/2\\
	1& 0& 1& 2& 2& 4& 4& 4& 3/2\\
\end{tabular}\right\}\]

$\alpha_{i}$ are roots of $t^{2}-\frac{1}{16} t -\frac{1}{256}$

$\beta_{i}$ are roots of $t^{3}+\frac{3}{32} t^{2}-\frac{1}{256} t +\frac{5}{8192}$

\medskip

$M_0 = \left[ \begin {array}{cccc} 1&0&0&0\\ \noalign{\medskip}1&1&0&0
\\ \noalign{\medskip}0&320&1&0\\ \noalign{\medskip}0&0&1&1\end {array}
\right]$
$M_{\frac{1}{16}} = \left[ \begin {array}{cccc} -1&4&3/8&1/2\\ \noalign{\medskip}0&-5&-1/
8&-1/8\\ \noalign{\medskip}0&960&21&20\\ \noalign{\medskip}0&-768&-16&
-15\end {array} \right]
$
$M_{-\frac{1}{16}} = \left[ \begin {array}{cccc} -3&84&1&3/4\\ \noalign{\medskip}0&-39&-3/
8&-1/4\\ \noalign{\medskip}128&8832&77&48\\ \noalign{\medskip}-192&-
6848&-54&-31\end {array} \right]$
$M_{\alpha_1} = \left[ \begin {array}{cccc} -1&-36&-3/8&-1/4\\ \noalign{\medskip}1&19
&3/16&1/8\\ \noalign{\medskip}-192&-3456&-35&-24\\ \noalign{\medskip}
160&2880&30&21\end {array} \right]$
$M_{\alpha_2} = \left[ \begin {array}{cccc} -1&-44&-3/8&-1/4\\ \noalign{\medskip}1&23
&3/16&1/8\\ \noalign{\medskip}-256&-5632&-47&-32\\ \noalign{\medskip}
224&4928&42&29\end {array} \right]$

\medskip

\textbf{Arr. No. 256}
\begin{center}
	\mbox{\(\displaystyle\Theta^{4}\)}
	\mbox{\(\displaystyle+2^{4}t(112 \Theta^{4}-544 \Theta^{3}-392 \Theta^{2}-120 \Theta -17)\)}
	\mbox{\(\displaystyle-2^{16}t^{2}(56 \Theta^{4}+176 \Theta^{3}-206 \Theta^{2}-128 \Theta -29)\)}
	\mbox{\(\displaystyle-2^{26}t^{3}(52 \Theta^{4}-264 \Theta^{3}-195 \Theta^{2}-57 \Theta -2)\)}
	\mbox{\(\displaystyle+2^{37}t^{4}(2 \Theta +1)(20 \Theta^{3}+18 \Theta^{2}-\Theta -4)\)}
	\mbox{\(\displaystyle-2^{48}t^{5}(\Theta +1)^{2}(2 \Theta +1)(2 \Theta +3)\)}
\end{center}

\medskip

\[\left\{\begin{tabular}{*{5}c}
	-{$\frac{1}{2048}$}& 0& {$\frac{1}{1024}$}& {$\frac{1}{256}$}& $\infty$\\
	\hline  
	0& 0& 0& 0& 1/2\\
	1& 0& 1/2& 1& 1\\
	3& 0& 1/2& 1& 1\\
	4& 0& 1& 2& 3/2\\
\end{tabular}\right\}\]

\medskip

$M_0 =  \left[ \begin {array}{cccc} 1&0&0&0\\ \noalign{\medskip}1&1&0&0\\ \noalign{\medskip}0&32&1&0\\ \noalign{\medskip}0&0&1&1\end {array} \right] $
$M_{\frac{1}{1024}} = 
\left[ \begin {array}{cccc} -1&-4&1/4&1/2\\ \noalign{\medskip}0&1&-1/
4&-1/4\\ \noalign{\medskip}0&0&5&4\\ \noalign{\medskip}0&0&-6&-5
\end {array} \right]$
$M_{\frac{1}{256}} =  \left[ \begin {array}{cccc} 5&4&0&-1/2\\ \noalign{\medskip}4&5&0&-1/2\\ \noalign{\medskip}-32&-32&1&4\\ \noalign{\medskip}64&64&0&-7\end {array} \right] $

\medskip

\textbf{Arr. No. 257}
\begin{center}
	\mbox{\(\displaystyle\Theta^{4}\)}
	\mbox{\(\displaystyle-\frac{2^{2}}{5}t(148 \Theta^{4}+392 \Theta^{3}+341 \Theta^{2}+145 \Theta +25)\)}
	\mbox{\(\displaystyle+\frac{2^{4}}{5^{2}}t^{2}(4096 \Theta^{4}+32128 \Theta^{3}+57016 \Theta^{2}+37920 \Theta +9175)\)}
	\mbox{\(\displaystyle+\frac{2^{8}}{5^{2}}t^{3}(6656 \Theta^{4}+7680 \Theta^{3}-36960 \Theta^{2}-49920 \Theta -16985)\)}
	\mbox{\(\displaystyle-\frac{2^{15}}{5^{2}}t^{4}(512 \Theta^{4}+4864 \Theta^{3}+9136 \Theta^{2}+6464 \Theta +1587)\)}
	\mbox{\(\displaystyle-\frac{2^{20}}{5^{2}}t^{5}(4 \Theta +3)^{2}(4 \Theta +5)^{2}\)}
\end{center}

\medskip
 
\[\left\{\begin{tabular}{*{5}c}
	-5/64& 0& 1/64& 1/16& $\infty$\\ 
	\hline
	0& 0& 0& 0& 3/4\\
	1& 0& 1/2& 1& 3/4\\
	3& 0& 1/2& 1& 5/4\\
	4& 0& 1& 2& 5/4\\
\end{tabular}\right\}\]

\medskip

$M_0 =  \left[ \begin {array}{cccc} 1&0&0&0\\ \noalign{\medskip}1&1&0&0\\ \noalign{\medskip}0&160&1&0\\ \noalign{\medskip}0&0&1&1\end {array} \right] $
$M_{\frac{1}{64}} = \left[ \begin {array}{cccc} -1&6&3/8&1/2\\ \noalign{\medskip}0&-3&-1/
8&-1/8\\ \noalign{\medskip}0&320&11&10\\ \noalign{\medskip}0&-256&-8&-
7\end {array} \right] $
$M_{\frac{1}{16}} =  \left[ \begin {array}{cccc} 5&-4&-1/4&-1/2\\ \noalign{\medskip}2&-1&-1/8&-1/4\\ \noalign{\medskip}-96&96&7&12\\ \noalign{\medskip}64&-64&-4&-7\end {array} \right] $

\medskip

\textbf{Arr. No. 262}
\begin{center}
	\mbox{\(\displaystyle\Theta^{4}\)}
	\mbox{\(\displaystyle-2^{2}t(16 \Theta^{4}+32 \Theta^{3}+31 \Theta^{2}+15 \Theta +3)\)}
	\mbox{\(\displaystyle+\frac{2^{4}}{5}t^{2}(736 \Theta^{4}+2368 \Theta^{3}+3848 \Theta^{2}+2960 \Theta +915)\)}
	\mbox{\(\displaystyle-\frac{2^{10}}{5}t^{3}(304 \Theta^{4}+1176 \Theta^{3}+2337 \Theta^{2}+2313 \Theta +891)\)}
	\mbox{\(\displaystyle+\frac{2^{12}3}{5^{2}}t^{4}(2608 \Theta^{4}+10688 \Theta^{3}+21652 \Theta^{2}+23580 \Theta +9945)\)}
	\mbox{\(\displaystyle-\frac{2^{16}3}{5^{2}}t^{5}(2784 \Theta^{4}+11616 \Theta^{3}+21812 \Theta^{2}+22396 \Theta +9191)\)}
	\mbox{\(\displaystyle+\frac{2^{21}3}{5^{2}}t^{6}(1232 \Theta^{4}+5232 \Theta^{3}+9332 \Theta^{2}+7968 \Theta +2649)\)}
	\mbox{\(\displaystyle-\frac{2^{25}3^{2}}{5^{2}}t^{7}(304 \Theta^{4}+1312 \Theta^{3}+2472 \Theta^{2}+1992 \Theta +559)\)}
	\mbox{\(\displaystyle+\frac{2^{30}3}{5^{2}}t^{8}(280 \Theta^{4}+1216 \Theta^{3}+2491 \Theta^{2}+2337 \Theta +827)\)}
	\mbox{\(\displaystyle-\frac{2^{32}}{5^{2}}t^{9}(1664 \Theta^{4}+7200 \Theta^{3}+13692 \Theta^{2}+11988 \Theta +3951)\)}
	\mbox{\(\displaystyle+\frac{2^{38}}{5^{2}}t^{10}(164 \Theta^{4}+832 \Theta^{3}+1751 \Theta^{2}+1731 \Theta +663)\)}
	\mbox{\(\displaystyle-\frac{2^{40}}{5^{2}}t^{11}(160 \Theta^{4}+928 \Theta^{3}+2072 \Theta^{2}+2072 \Theta +777)\)}
	\mbox{\(\displaystyle+\frac{2^{44}}{5^{2}}t^{12}(2 \Theta +3)^{4}\)}
\end{center}

\medskip

\[\left\{\begin{tabular}{*{8}c}
	0& {$\frac{1}{16}$}& $\alpha_{1}$& $\alpha_{2}$& $\beta_{1}$& $\beta_{2}$& $\beta_{3}$& $\infty$\\
	\hline
	0& 0& 0& 0& 0& 0& 0& 3/2\\
	0& {$\frac{1}{2}$}& 1/2& 1/2& 1& 1& 1& 3/2\\
	0& 1/2& 1/2& 1/2& 3& 3& 3& 3/2\\
	0& 1& 1& 1& 4& 4& 4& 3/2\\
\end{tabular}\right\}\]

$\alpha_{i}$ are roots of $t^{2}-\frac{1}{16} t +\frac{1}{256}$

$\beta_{i}$ are roots of $t^{3}-\frac{3}{16} t^{2}-\frac{5}{4096}$

\medskip

$M_0 =  \left[ \begin {array}{cccc} 1&0&0&0\\ \noalign{\medskip}1&1&0&0\\ \noalign{\medskip}0&1120&1&0\\ \noalign{\medskip}0&0&1&1\end {array} \right] $
$M_{\frac{1}{16}} = \left[ \begin {array}{cccc} -1&44&3/7&1/2\\ \noalign{\medskip}0&-11&-
1/14&-1/14\\ \noalign{\medskip}0&6720&41&40\\ \noalign{\medskip}0&-
5040&-30&-29\end {array} \right]$

$M_{\alpha_1} = \left[ \begin {array}{cccc} 5&80&3/14&1/7
\\ \noalign{\medskip}-2&-39&-3/28&-1/14
\\ \noalign{\medskip}1568&31360&85&56\\ \noalign{\medskip}-1344&-26880
&-72&-47\end {array} \right]$
$M_{\alpha_2} = \left[ \begin {array}{cccc} -3&0&1/14&1/7
\\ \noalign{\medskip}-2&1&1/28&1/14
\\ \noalign{\medskip}672&0&-11&-24\\ \noalign{\medskip}-448&0&8&17
\end {array} \right]$

\medskip

\textbf{Arr. No 266}
\begin{center}
\(\Theta\, \left( \Theta-1 \right)  \left(\Theta -\frac12\right) ^{2}
+\frac14\,t\Theta\, \left( 44\,{\Theta}^{3}-48\,{\Theta}^{2}+37\,\Theta-6 \right) 
+{t}^{2} \left( 50\,{\Theta}^{4}-56\,{\Theta}^{3}+40\,{\Theta}^{2}-\frac52\,\Theta+\frac38 \right) 
+{t}^{3} \left( 120\,{\Theta}^{4}-288\,{\Theta}^{3}-75\,{\Theta}^{2}-105\,\Theta-21 \right) 
+{t}^{4} \left( 112\,{\Theta}^{4}-1008\,{\Theta}^{3}-718\,{\Theta}^{2}-720\,\Theta-{\frac {303}{2}} \right) 
+{t}^{5} \left( -224\,{\Theta}^{4}-2464\,{\Theta}^{3}-1924\,{\Theta}^{2}-1628\,\Theta-324 \right) 
+{t}^{6} \left( -960\,{\Theta}^{4}-4224\,{\Theta}^{3}-4296\,{\Theta}^{2}-2448\,\Theta-450 \right) 
+{t}^{7} \left( -1600\,{\Theta}^{4}-4992\,{\Theta}^{3}-6368\,{\Theta}^{2}-3504\,\Theta-696 \right)
-32\,{t}^{8} \left( 2\,\Theta+1 \right)  \left( 22\,{\Theta}^{3}+57\,{\Theta}^{2}+59\,\Theta+21 \right) 
-128\,{t}^{9} \left( 2\,\Theta+3 \right)  \left( 2\,\Theta+1 \right)  \left( \Theta+1 \right) ^{2}
\)

\medskip

\(\left\{
\begin {array}{cccccccc}
1/2&0&-1/4&-1/2&-1&(-1+\sqrt{-3})/4&(-1-\sqrt{-3})/4&\infty\\\hline
0&0&0&0&0&0&0&1/2\\
1&1/2&1&1/2&1&1&1&1\\
1&1/2&1&1/2&1&3&3&1\\
2&1&2&1&2&4&4&3/2
\end {array} \right\} \)
\end{center}

\medskip

\textbf{Arr. No. 274}
\begin{center}
	\mbox{\(\displaystyle\Theta^{4}\)}
	\mbox{\(\displaystyle+2^{4}t(4480 \Theta^{4}-6016 \Theta^{3}-3632 \Theta^{2}-624 \Theta -57)\)}
	\mbox{\(\displaystyle+2^{14}t^{2}(56512 \Theta^{4}-238208 \Theta^{3}+88016 \Theta^{2}+21584 \Theta +2943)\)}
	\mbox{\(\displaystyle-2^{24}3^{2}t^{3}(93952 \Theta^{4}+21248 \Theta^{3}+15264 \Theta^{2}+2176 \Theta +155)\)}
	\mbox{\(\displaystyle-2^{34}3^{3}t^{4}(41664 \Theta^{4}+57088 \Theta^{3}+4448 \Theta^{2}-21248 \Theta -7191)\)}
	\mbox{\(\displaystyle+2^{48}3^{3}13t^{5}(\Theta +1)(808 \Theta^{3}+2352 \Theta^{2}+2099 \Theta +582)\)}
	\mbox{\(\displaystyle-2^{58}3^{5}13^{2}t^{6}(\Theta +1)(\Theta +2)(2 \Theta +1)(2 \Theta +5)\)}
\end{center}

\medskip

\[\left\{\begin{array}{*{6}c}
	-{\frac{1}{3072}}& -{\frac{1}{39936}}& 0& {\frac{1}{9216}}& {\frac{1}{1024}}& \infty\\
	\hline
	0& 0& 0& 0& 0& 1/2\\
	1& 1& 0& 1& 1/2& 1\\
	1& 3& 0& 1& 1/2& 2\\
	2& 4& 0& 2& 1& 5/2\\
\end{array}\right\}\]

\medskip

$M_0 =  \left[ \begin {array}{cccc} 1&0&0&0\\ \noalign{\medskip}1&1&0&0\\ \noalign{\medskip}0&4&1&0\\ \noalign{\medskip}0&0&1&1\end {array} \right] $
$M_{\frac{1}{9216}} =  \left[ \begin {array}{cccc} 1&0&-1&-1\\ \noalign{\medskip}0&1&0&0\\ \noalign{\medskip}0&0&1&0\\ \noalign{\medskip}0&0&0&1\end {array} \right] $
$M_{-\frac{1}{3072}} =  \left[ \begin {array}{cccc} 1&0&0&0\\ \noalign{\medskip}4&5&1&0\\ \noalign{\medskip}-16&-16&-3&0\\ \noalign{\medskip}32&32&8&1\end {array} \right] $

$M_{\frac{1}{1024}}
= \left[ \begin {array}{cccc} 5&0&7&5\\ \noalign{\medskip}-10&-5&-13&-8
\\ \noalign{\medskip}28&20&35&20\\ \noalign{\medskip}-48&-32&-60&-35
\end {array} \right] $

\end{document}